\documentclass[12pt,reqno,psfig,openbib]{amsart}

\usepackage[pagebackref=true, colorlinks=true, citecolor=blue]{hyperref}
\usepackage{amssymb,amsmath,graphicx,amsfonts,euscript}
\usepackage{fancyhdr}
\usepackage{epsfig}
\usepackage{setspace}
\usepackage{dsfont}
\usepackage[all]{xy}
\usepackage{amsmath}
\usepackage{enumitem}
\usepackage{tikz}
\usetikzlibrary{quotes,angles}

\usepackage{array}

\usepackage{caption}
\usepackage{subcaption}

\usepackage{soul}

\usepackage{float}

 \usepackage{pst-grad} %
 \usepackage{pst-plot} %

\newtheorem{theorem}{Theorem}[section]

\newtheorem{lem}[theorem]{Lemma}

\numberwithin{equation}{section}
\numberwithin{figure}{section}

 \usepackage[left=1.05in,top=1.15in,right=1.05in]{geometry}
\usepackage{verbatim}

\newcommand{\spacer}{\vspace{1.5mm}}

\date{\today}

\renewcommand{\epsilon}{\varepsilon}
\newcommand{\ep}{\varepsilon}

\newcommand{\pa}{\partial}

\newcommand{\sig}{\sigma}

\begin{document}

\title[sl- PINNs for steep reaction-diffusion equations in polygonal domains]
{Singular layer PINN methods for steep reaction-diffusion equations in convex polygonal domains}

\author[
G.-M. Gie, 
Y. Hong, and 
C.-Y.  Jung]
{
Gung-Min Gie$^{1}$, 
Youngjoon Hong$^{2}$, and   
Chang-Yeol  Jung$^3$}
\address{$^1$ Department of Mathematics, University of Louisville, Louisville, KY 40292}
\address{$^2$ Department of Mathematical Sciences \& Research Institute of Mathematics, Seoul National University, Seoul 08826, Korea}
\address{$^3$ Department of Mathematical Sciences, Ulsan National Institute of Science and Technology, 
Ulsan 44919, Korea}
\email{gungmin.gie@louisville.edu}
\email{hongyj@snu.ac.kr}
\email{cjung@unist.ac.kr}

\begin{abstract}
We propose a singular layer Physics-Informed Neural Network (sl-PINN) framework for solving singularly perturbed reaction-diffusion equations on convex polygonal domains. Such problems are characterized by steep boundary layers and corner singularities when the diffusivity parameter is small, posing significant challenges for conventional numerical methods and standard PINNs. 
To address these difficulties, we incorporate analytically derived corner boundary layer correctors into the neural network architecture, enabling accurate resolution of multiscale features near geometric singularities. 
Numerical experiments on various polygonal domains confirm that our sl-PINN achieves substantially higher accuracy than standard PINNs, particularly in the small-diffusivity regime, where sharp transitions of the solution occur. This work illustrates the advantage of integrating classical asymptotic techniques with neural network-based solvers for challenging singular perturbation problems.

\end{abstract}

\maketitle

\section{Introduction}\label{S. Intro}

Singularly perturbed reaction-diffusion equations arise in a wide range of scientific and engineering contexts, from chemical kinetics and biological pattern formation to fluid transport and material science. 
These problems are characterized by the presence of a small diffusivity parameter, that induces steep gradients and localized singular layers of the solution near boundaries or internal interfaces. In polygonal domains, the interaction between sharp boundary layers and geometric singularities at corners further complicates the analysis and computation, and it often requires  specialized asymptotic techniques to resolve the singular behavior of solutions to the problem; see, e.g., 
\cite{Cia, Gri, book18, HK82, RST96}.  
From the computational point of view, traditional numerical methods, such as finite element or finite volume schemes, applied to polygonal domains with sharp corners typically rely on highly refined meshes or problem-specific treatments near the singular layers to handle sharp gradients; see, e.g., \cite{CAVITY_2, DNT, CAVITY_3, GAR, CAVITY_1, JPT17}.

Main goal of this article is developing a semi analytic methodology in machine learning 
to accurately approximate boundary layers of a singular perturbed boundary value problem in a domain with sharp corners. 
To this end, we consider the reaction-diffusion equation at a small diffusivity in a convex polygonal domain $\Omega$,    
\begin{equation}\label{rd_2d} 
    \left\{
    \begin{array}{rl}
    \spacer
        - \varepsilon \Delta u + u = f, & \text{in } \Omega, \\
        u = 0, & \text{on } \partial \Omega,
    \end{array}
    \right.
\end{equation}
where \(\varepsilon >0\) is a small diffusivity (perturbation)  parameter and 
\(f \) is a given smooth data.

At a small diffusivity $\ep>0$, the solution $u$ to \eqref{rd_2d} exhibits steep gradients arising from two primary sources,  
corner singularities induced by the domain geometry, and boundary layers resulting from the small diffusivity $\ep$, and those two singular behaviors interact near each corner of the domain.   
In fact, multiplying equation $\eqref{rd_2d}_1$ by \(u\) and integrating over \(\Omega\), we obtain the following estimates: 
\begin{align}
\|u\|_{L^2(\Omega)} \leq c, \quad \|u\|_{H^1(\Omega)} \leq c\varepsilon^{-1/2},
\end{align}
where \(c\) is a constant depending on the data but independent of \(\varepsilon\).  The second inequality indicates the steepness of the solution $u$ as \(\varepsilon\) decreases, emphasizing the multiscale nature of the problem due to boundary layers; see Section~\ref{sec_bl1} below.

Recently, Physics-Informed Neural Networks (PINNs) have emerged as a mesh-free alternative for solving partial differential equations by embedding the governing equations into the loss function of a neural network; see the brief overview on PINNs below in Section \ref{overview_pinn}. 
Although PINNs have demonstrated effectiveness across a variety of problems \cite{
KKLPWY21, 
KZK19, 
LMMK21, 
LPYWVJ21, 
LLF98, 
MZK20, 
GLK19,
RPK19,  
WTP21, 
YMK21}, they encounter significant challenges when applied to domains with singularities, such as corners or regions with sharp gradients (boundary or interior layers); see, e.g., \cite{
ACD, 
PINN_bl01, 
BN18, 
Tony9, CF21, 
pinn_lim,  
FT20, 
McF06, MM09,  
RB19,  
SDBSK20, 
FSF22}.  
The main difficulties include gradient explosions, high computational cost for fine-scale resolution, and challenges in enforcing boundary conditions. In particular, imposing Dirichlet conditions on complex polygonal domains is nontrivial due to geometric complexity and non-smooth or disconnected boundaries.  
Despite growing interest in PINNs, limited progress has been made in addressing these issues, and standard network architectures of PINNs often fail to accurately capture sharp transitions near boundaries and corners.

Following the methodology developed in \cite{
CGHJ_Burgers, 
CGHJ_PPF, 
GHJL, 
GHJM, 
GHJ, 
JKN25}, 
we aim to develop a semi-analytic version of Physics-Informed Neural Network (PINN) methods that effectively predict the steep behavior of solutions to the 
singularly perturbed boundary value problem (\ref{rd_2d}), particularly in domains with sharp corners. 
The novelty of our method lies in its seamless integration of analytic layer correctors into a PINN framework on polygonal domains, which exhibit distinct singularities not present in smooth geometries. While earlier works have explored asymptotic-informed PINNs in simple 1D or smooth 2D domains, our sl-PINN formulation in this article is the first to systematically incorporate both boundary and corner layer correctors for complex geometries with corners. 
This enables robust and accurate resolution of singular perturbation problems even in challenging domains where standard methods struggle. 

To address the corner singularities and boundary layers of our model problem (\ref{rd_2d}), in Section~\ref{sec_bl1} we present a detailed boundary layer analysis for the model reaction-diffusion equation in domains with corners. We begin with the construction of corner boundary layer (CBL) correctors in a sectorial domain and systematically extend this analysis to general convex polygonal domains. 
In Section~\ref{sec_numer}, we construct the singular-layer PINN (sl-PINN), which enrich the conventional PINN architecture with the analytically derived CBL correctors. 
We then perform a series of numerical experiments to compare the performance of sl-PINNs and standard PINNs across various polygonal domains and diffusivity regimes. 
Finally, Section~\ref{S.con} summarizes our main results and discusses potential directions for future research, including extensions to nonlinear problems and more complex geometries.

\section{Boundary Layer Analysis and Singular Layer PINNs (sl-PINN)}\label{sec_bl1}

The main challenge in boundary layer analysis for equation (\ref{rd_2d}) in a polygonal domain lies in capturing the steep behavior of the solution near each corner. Hence, we start in Section \ref{S.onS} below analyzing the local behavior of $u$ in a sectorial domain near a corner. 
This local analysis forms the foundation for later extending the results to general polygonal domains in Section \ref{sec_bl2}.

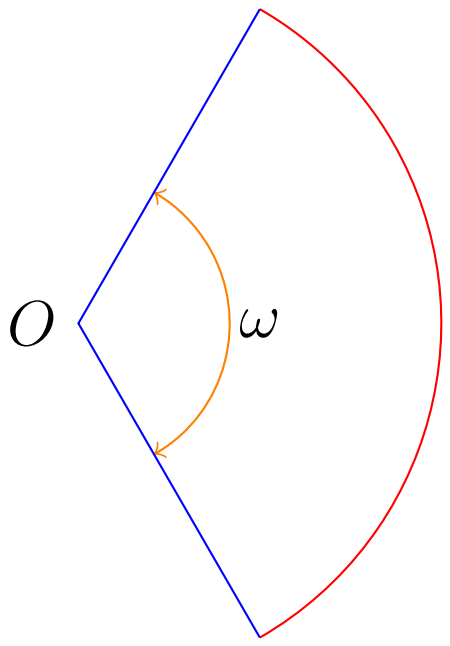
\begin{figure}[htbp]
\centering
\begin{tikzpicture}[scale=0.8]
\draw (0,0) coordinate (p1)
      (-0.5*3,1.732/2*3) coordinate (p2) node[anchor=east]{$O$}
      (0,1.732*3) coordinate (p3)
      pic["$\omega$", draw=orange, <->, angle eccentricity=1.2, angle radius=1cm]
      {angle=p1--p2--p3};
\draw[red] (0,0) arc (-60:60:3);
\draw[blue] (0,0) -- ++(-60-180:3) -- +(60:3);    
\end{tikzpicture}
\caption{A sectorial domain \(S\)}\label{sectorial_domain}
\end{figure}

\subsection{Corner Boundary Layer Correctors (CBLs) in a Sectorial Domain}\label{S.onS}
To understand the singular behavior near a corner of solutions to \eqref{rd_2d}, 
we consider the problem in a sectorial domain \( S \)  centered at the origin $(0,0)$; see Figure~\ref{sectorial_domain}:
\begin{equation}\label{linear_rd}
    \left\{
    \begin{array}{rl}
        - \varepsilon\Delta u + u = f, & \text{in } S, \\
        u = 0, & \text{on } \partial S.
    \end{array}
    \right.
\end{equation}

Using the polar coordinates \((r,\eta)\),  
\[
x = r \cos \eta, \quad 
y = r \sin \eta,
\]
we write \(S\) in the form, 
\[
S = \left\{ (r,\eta) \mid 0< r < R,\ \eta_0 < \eta < \eta_1  = \eta_0 + \omega \right\}, 
\quad 
\text{for fixed } \eta_0, \, \omega >0
.
\]
To study the asymptotic behavior of solutions to (\ref{linear_rd}), 
we follow the methodology introduced in, e.g., \cite{book18} and perform the boundary layer analysis:

Setting \(\varepsilon = 0\) in  (\ref{linear_rd}) , we find that the corresponding limit problem as  
\begin{equation}\label{lim_0}
    u^0 = f,
\end{equation}
which is independent of \(\varepsilon\). 

When we apply the analytic result in this section to a polygonal domain below, 
we will employ the local sectorial domain and focus on the analysis near each corner and two sides around the corner only. As we do not require any information on the remaining one side, i.e., at $r= R$, for simplicity, we assume here that
\begin{equation}\label{assump1}
f = 0 \quad \text{at } r = R,
\end{equation}
which implies \(u^0 = 0\) at \(r=R\). 
We then focus on the discrepancies \(u - u^0\) along the remaining boundary segments, specifically at \(\eta = \eta_0\) and \(\eta = \eta_1\).

To capture the singular behavior of \(u\), subtracting (\ref{lim_0}) from (\ref{linear_rd}), we write an asymptotic equation for the corrector \(\theta := u - u^0\) as
\begin{equation}\label{eq_rd}
    \left\{
    \begin{array}{rl}
        - \varepsilon\Delta \theta + \theta = \varepsilon\Delta u^0, & \text{in } S,\\
        \theta = - u^0|_{\partial S}, & \text{on } \partial S.
    \end{array}
    \right.
\end{equation}

We write the differential operators in the polar coordinates:
\begin{subequations}\label{pol_op}
\begin{align}
\frac{\partial}{\partial x} &= \cos \eta \frac{\partial}{\partial r} - \frac{\sin \eta}{r} \frac{\partial}{\partial \eta},  
&
\frac{\partial}{\partial y} &= \sin \eta \frac{\partial}{\partial r} + \frac{\cos \eta}{r} \frac{\partial}{\partial \eta},
\end{align}
and %
\begin{equation}\label{lap}
\Delta = \frac{\partial^2}{\partial r^2} + \frac{1}{r} \frac{\partial}{\partial r} + \frac{1}{r^2} \frac{\partial^2}{\partial \eta^2}.
\end{equation}
\end{subequations}
Then we notice that 
\begin{align}
\left| \frac{\partial u}{\partial r} \right| 
= \left| (\cos \eta, \sin \eta) \cdot \nabla u \right| \leq |\nabla u|, %
\qquad
\left| \frac{1}{r} \frac{\partial u}{\partial \eta} \right| 
= \left| (-\sin \eta, \cos \eta) \cdot \nabla u \right| \leq |\nabla u|. \label{est1}
\end{align}
Thanks to the expressions above, the equation~\eqref{eq_rd}$_1$ is written in the polar coordinates in the form,   
\begin{equation}\label{e:corrector_polar}
- \varepsilon \frac{\partial^2 \theta}{\partial r^2} - \varepsilon \frac{1}{r} \frac{\partial \theta}{\partial r} - \varepsilon \frac{1}{r^2} \frac{\partial^2 \theta}{\partial \eta^2} + \theta = \varepsilon \Delta u^0.
\end{equation}

To study the singular behavior near \(\eta = \eta_0\), 
we introduce the stretched variable \(\bar{\eta} = (\eta - \eta_0)/\sqrt{\varepsilon}\) and consider 
the leading-order approximation \(\bar{\theta} = \bar{\theta}(r, \bar{\eta})\) for the equation  (\ref{e:corrector_polar}) near $\eta = \eta_0$:
\begin{align}\label{obl_0}
\left\{
\begin{array}{rl}
\spacer
- \varepsilon \dfrac{1}{r^2} \dfrac{\partial^2 \bar{\theta}}{\partial \eta^2} + \bar{\theta} = 0, & \quad \bar{\eta} >0, \\
\spacer
\bar{\theta} = -u^0|_{\eta = \eta_0}, & \quad \text{at } \bar{\eta} = 0, \\
\bar{\theta} \to 0, & \quad \text{as } \bar{\eta} \to \infty.
\end{array}
\right.
\end{align}
This yields the explicit expression of $\bar{\theta}$ as 
\begin{equation}\label{theta0_explicit_bar}
\bar{\theta} = - u^0|_{\eta = \eta_0} \exp\left( \frac{r}{\sqrt{\varepsilon}} (\eta_0 - \eta) \right).
\end{equation}

Similarly, near \(\eta = \eta_1\) with the stretched variable \(\tilde{\eta} = (\eta_1 - \eta)/\sqrt{\varepsilon}\), 
we define a corrector \(\tilde{\theta} = \tilde{\theta}(r, \tilde{\eta})\) 
by 
\begin{equation}\label{theta0_explicit_til}
\tilde{\theta} = - u^0|_{\eta = \eta_1} \exp\left( \frac{r}{\sqrt{\varepsilon}} (\eta - \eta_1) \right), 
\end{equation}
as a solution of  
\begin{align}\label{obl_1}
\left\{
\begin{array}{rl}
\spacer
- \varepsilon \dfrac{1}{r^2} \dfrac{\partial^2 \tilde{\theta}}{\partial \eta^2} + \tilde{\theta} = 0, & \quad \tilde{\eta}>0, \\
\spacer
\tilde{\theta} = -u^0|_{\eta = \eta_1}, & \quad \text{at } \tilde{\eta} = 0, \\
\tilde{\theta} \to 0, & \quad \text{as } \tilde{\eta} \to \infty.
\end{array}
\right.
\end{align}

Using the correctors above, 
we introduce an asymptotic expansion of $u$ in the form, 
\begin{equation}\label{e:u_exp_sectorial}
    u \simeq u^0 + \bar{\theta} \, \frac{\eta_1 - \eta}{\omega} + \tilde{\theta} \, \frac{\eta - \eta_0}{\omega}. 
\end{equation}
\smallskip

Now, to validate our asymptotic expansion (\ref{e:u_exp_sectorial}) of $u$, 
we define the difference  between $u$ and the expansion as  
\begin{align} \label{ww}
w =  u - u^0 - \bar{\theta} \, \frac{\eta_1 - \eta}{\omega} - \tilde{\theta} \, \frac{\eta - \eta_0}{\omega}.
\end{align}

Using the assumption \eqref{assump1} as well as the boundary conditions \eqref{obl_0} and \eqref{obl_1}, 
we notice that \( w = 0 \) on \( \partial S \). 
Hence, 
using \eqref{lim_0}, \eqref{linear_rd}, and \eqref{ww}, 
we find that \( w \) satisfies the equation, 
\begin{equation} \label{w_eq}
\begin{cases}
- \varepsilon \Delta w + w = \varepsilon \Delta u^0 + \varepsilon \Delta \mathcal{R} - \mathcal{R}, & \text{in } S, \\
w = 0, & \text{on } \partial S,
\end{cases}
\end{equation}
where
\begin{equation}
\mathcal{R} = \mathcal{R}_1 + \mathcal{R}_2 := \bar{\theta} \, \frac{\eta_1 - \eta}{\omega} + \tilde{\theta} \, \frac{\eta - \eta_0}{\omega}.
\end{equation}

To estimate \( w \), multiplying $(\ref{w_eq})_1$ by \( w \) and integrating over \( S \), we see that
\begin{equation}\label{w_est_temp}
\begin{array}{rl}
\varepsilon\|\nabla w\|^2_{L^2(S)} + \|w\|^2_{L^2(S)} 
    & \spacer \displaystyle 
    = 
        \varepsilon\int_{ S} \Delta u^0\, w\, dxdy 
        + 
        \sum_{i=1}^2\int_{ S} \left(\varepsilon\Delta \mathcal{R}_i - \mathcal{R}_i\right)w\, dxdy\\
    & \displaystyle 
    \leq
        c  \ep^2
        +
        \dfrac{1}{2}\| w \|_{L^2(S)}^2
        + 
        \sum_{i=1}^2\int_{ S} \left(\varepsilon\Delta \mathcal{R}_i - \mathcal{R}_i\right)w\, dxdy
        , 
\end{array}
\end{equation}
and thus 
\begin{equation}\label{w_est}
\varepsilon\|\nabla w\|^2_{L^2(S)} + \dfrac{1}{2} \|w\|^2_{L^2(S)} 
    \leq
        c  \ep^2 
        + 
        \sum_{i=1}^2\int_{ S} \left(\varepsilon\Delta \mathcal{R}_i - \mathcal{R}_i\right)w\, dxdy.
\end{equation}

Noting that  
$\varepsilon r^{-2} \partial^2\bar{\theta}/\partial\eta^2-\bar{\theta} = 0$,  
we simplify the second term on the right-hand side of \eqref{w_est} as 
\begin{align}\label{r1}
\begin{split}
\varepsilon\Delta \mathcal{R}_1 - \mathcal{R}_1  
&= \varepsilon\frac{\partial^2 \mathcal{R}_1}{\partial r^2} + \varepsilon\frac{1}{r}\frac{\partial \mathcal{R}_1}{\partial r} + \varepsilon\frac{1}{r^2}\frac{\partial^2 \mathcal{R}_1}{\partial \eta^2} - \mathcal{R}_1 \\
&= \left(\varepsilon\frac{\partial^2 \bar{\theta}}{\partial r^2} + \varepsilon\frac{1}{r}\frac{\partial \bar{\theta}}{\partial r} \right)\frac{\eta_1 - \eta}{\omega} - \varepsilon\frac{2}{r^2}\frac{\partial \bar{\theta}}{\partial \eta} \, \frac{1}{\omega}, 
\end{split}
\end{align}
and  
\begin{align}\label{r2}
\begin{split}
\varepsilon\Delta \mathcal{R}_2 - \mathcal{R}_2  
&= \left(\varepsilon\frac{\partial^2 \tilde{\theta}}{\partial r^2} + \varepsilon\frac{1}{r}\frac{\partial \tilde{\theta}}{\partial r} \right)\frac{\eta  - \eta_0}{\omega} - \varepsilon\frac{2}{r^2}\frac{\partial \tilde{\theta}}{\partial \eta} \, \frac{1}{\omega}. 
\end{split}
\end{align}

We write  
\begin{align}
\begin{split}
\int_{ S} \big(\varepsilon \Delta \mathcal{R}_1 - \mathcal{R}_1\big) w \, dxdy
&\leq 
    \ep
    \int_{ S} \left( \left|\frac{\partial^2 \bar{\theta}}{\partial r^2}\right| 
    + 
    \left|\frac{1}{r}\frac{\partial \bar{\theta}}{\partial r} \right| 
    + 
    \frac{2}{\omega}\left|\frac{1}{r^2}\frac{\partial \bar{\theta}}{\partial\eta} \right|\right)|w| \, dxdy, 
\end{split}
\end{align}
and hence, to estimate the last three terms, it suffices to estimate integrals of the form,   
\[
\int_{ S} |g| |w| \, dxdy, 
\quad
\text{where}
\quad
g = \frac{\partial^2\bar{\theta}}{\partial r^2}, \quad \frac{1}{r}\frac{\partial\bar{\theta}}{\partial r}, \quad \frac{1}{r^2}\frac{\partial\bar{\theta}}{\partial \eta}.
\]
For each choice of $g$, we observe that
\begin{align}\label{inter_lem}
\begin{split}
&\int_{ S} |g| |w| \, dxdy = \int_{\eta_0}^{\eta_1}\int_0^R  |g| |w| \, r\, dr d\eta \\
&\quad = \int_{\eta_0}^{\eta_1}\int_0^R  r^{\frac{3}{2}}(\eta-\eta_0) |g| |w| (\eta-\eta_0)^{-1} r^{-\frac{1}{2}} \, dr d\eta \\
&\quad \leq \text{(thanks to the Hardy inequality with $w|_{\partial S}=0$: see \cite{book18})} \\
&\quad \leq \frac{C}{4}\int_{\eta_0}^{\eta_1}\int_0^R  r^3 (\eta-\eta_0)^2 |g|^2 \, dr d\eta + \frac{1}{C} \int_{\eta_0}^{\eta_1}\int_0^R r^{-1}\left|\frac{\partial w}{\partial \eta}\right|^2  dr d\eta \\
&\quad \leq \text{(from \eqref{est1}, $|\pa_\eta w| \leq r |\nabla w|$)} \\
&\quad \leq \frac{C}{4}\int_{\eta_0}^{\eta_1}\int_0^R  r^3 (\eta-\eta_0)^2 |g|^2 \, dr d\eta + \frac{1}{C} \int_{ S} |\nabla w|^2 \, r dr d\eta,
\end{split}
\end{align}
where a constant \( C > 0 \) which will be determined below.  
We also note that, with \(\bar{u}(r) = u^0|_{\eta=\eta_0}\),
\begin{align}
\left|\frac{\partial^i \bar{\theta}}{\partial r^i}\right| &\leq \sum_{k=0}^i
\left|\frac{d^k \bar{u}(r)}{dr^k} \right| \left(\frac{\eta-\eta_0}{\sqrt{\varepsilon}}\right)^{i-k} \exp\left(\frac{r}{\sqrt{\varepsilon}} (\eta_0 - \eta)\right), \quad i \geq 0, \\
\left|\frac{\partial \bar{\theta}}{\partial \eta}\right| &\leq |\bar{u}(r)| \frac{r}{\sqrt{\varepsilon}} \exp\left(\frac{r}{\sqrt{\varepsilon}} (\eta_0 - \eta)\right).
\end{align}

To derive further estimates, we recall the following from Lemma 1.2 in \cite{book18}:
\begin{lem}
Let \( m \geq 0 \) be an integer and let \( 0 < c_0 < c \) be constants independent of \( \varepsilon \). There exists a constant \( \kappa_m > 0 \) such that for $\eta>\eta_0$, $r>0$,
\begin{align}
\left| r^m(\eta - \eta_0)^m \exp\left(c\frac{r}{\sqrt{\varepsilon}}(\eta_0 - \eta)\right) \right| &\leq \kappa_m \varepsilon^{\frac{m}{2}} \exp\left(c_0\frac{r}{\sqrt{\varepsilon}}(\eta_0 - \eta)\right).\label{ptwise_est_lem}
\end{align}
\end{lem}
Thanks to the lemma above,  
we now estimate the first term on the right-hand side of (\ref{inter_lem}) for each choice of $g$ as follows:
\begin{align}
\begin{split}
&\int_{\eta_0}^{\eta_1}\int_0^R  r^3 (\eta-\eta_0)^2 \left|\frac{\partial^2 \bar{\theta}}{\partial r^2}\right|^2 dr d\eta \\
&\quad \leq c
\int_{\eta_0}^{\eta_1}\int_0^R  r^3 (\eta-\eta_0)^2
\left(1 + \frac{(\eta-\eta_0)^2}{\varepsilon} + \frac{(\eta-\eta_0)^4}{\varepsilon^2}\right)
\exp\left(2 \frac{r}{\sqrt{\varepsilon}} (\eta_0 - \eta)\right) dr d\eta \\
&\quad \leq c 
\int_{\eta_0}^{\eta_1}\int_0^R  
\left(\varepsilon r + \frac{(\eta-\eta_0)}{\varepsilon} \varepsilon^{\frac{3}{2}} + \frac{(\eta-\eta_0)^3}{\varepsilon^2} \varepsilon^{\frac{3}{2}}\right)
\exp\left(c_0 \frac{r}{\sqrt{\varepsilon}} (\eta_0 - \eta)\right) dr d\eta \\
&\quad \leq c \varepsilon + c 
\int_{\eta_0}^{\eta_1} 
\left(\varepsilon^{\frac{1}{2}} + (\eta-\eta_0)^2 \varepsilon^{-\frac{1}{2}}\right) \sqrt{\varepsilon} \left(1-
\exp\left(c_0 \frac{R}{\sqrt{\varepsilon}} (\eta_0 - \eta)\right) \right) d\eta %
\leq c, 
\end{split}
\end{align}
\begin{align}
\begin{split}
&\int_{\eta_0}^{\eta_1}\int_0^R  r^3 (\eta-\eta_0)^2\left|\frac{1}{r}\frac{\partial \bar{\theta}}{\partial r}\right|^2 drd\eta \\
&\quad\leq c 
\int_{\eta_0}^{\eta_1}\int_0^R  r (\eta-\eta_0)^2
\Big(1 + \frac{(\eta-\eta_0)^2}{\ep}\Big)
\exp\Big(2\frac{r}{\sqrt{\ep}} (\eta_0-\eta)\Big) dr d\eta\\
&\quad\leq c 
\int_{\eta_0}^{\eta_1}\int_0^R  (\eta-\eta_0)
\Big(1 + \frac{(\eta-\eta_0)^2}{\ep}\Big) \sqrt{\ep}
\exp\Big(c_0\frac{r}{\sqrt{\ep}} (\eta_0-\eta)\Big) dr d\eta\\
&\quad\leq c 
\int_{\eta_0}^{\eta_1} 
\Big(1 + \frac{(\eta-\eta_0)^2}{\ep}\Big) \ep \left(1-
\exp\Big(c_0\frac{R}{\sqrt{\ep}} (\eta_0-\eta)\Big) \right)d\eta %
\leq c, 
\end{split}
\end{align}
\begin{align}
\begin{split}
&\int_{\eta_0}^{\eta_1}\int_0^R  r^3 (\eta-\eta_0)^2\left|\frac{1}{r^2}\frac{\partial \bar{\theta}}{\partial \eta} \right|^2 drd\eta \\
&\quad\leq c 
\int_{\eta_0}^{\eta_1}\int_0^R  r (\eta-\eta_0)^2
\frac{1}{\ep}
\exp\Big(2\frac{r}{\sqrt{\ep}} (\eta_0-\eta)\Big) dr d\eta\\
&\quad\leq c 
\int_{\eta_0}^{\eta_1}\int_0^R  (\eta-\eta_0)
\frac{1}{\sqrt{\ep}}
\exp\Big(c_0\frac{r}{\sqrt{\ep}} (\eta_0-\eta)\Big) dr d\eta\\
&\quad\leq c 
\int_{\eta_0}^{\eta_1} \left(1-
\exp\Big(c_0\frac{R}{\sqrt{\ep}} (\eta_0-\eta)\Big) \right)d\eta %
\leq c.
\end{split}
\end{align}
Using the estimates above, we infer from \eqref{inter_lem} 
\begin{align}
\int_{ S} |g| |w| \, dxdy \leq c + \frac{1}{C} \int_{ S} |\nabla w|^2 \, dxdy,
\end{align}
where \( g = \frac{\partial^2 \bar{\theta}}{\partial r^2}, \, r^{-1} \frac{\partial \bar{\theta}}{\partial r}, \, r^{-2} \frac{\partial \bar{\theta}}{\partial \eta} \),
and this implies that
\begin{align}\label{e:TEMP_GIE_1}
\int_{ S} \big(\varepsilon \Delta \mathcal{R}_1 - \mathcal{R}_1 \big) w \, dxdy \leq c \varepsilon + c_0 \frac{\varepsilon}{C} \|\nabla w\|_{L^2(S)}^2,
\end{align}
where $c,c_0 >0$ may be dependent on $\omega$, but independent of $\ep$. 
Exactly the same inequality as (\ref{e:TEMP_GIE_1}) holds for \(\int_{ S} \big(\varepsilon \Delta \mathcal{R}_2 - \mathcal{R}_2\big) w \, dxdy\) as well. 

From \eqref{w_est} we thus find that
\begin{align}
\varepsilon \|\nabla w\|_{L^2(S)}^2 + \frac{1}{2}\|w\|_{L^2(S)}^2 \leq c \varepsilon^2 + c \varepsilon + 2 c_0 \frac{\varepsilon}{C} \|\nabla w\|_{L^2(S)}^2.
\end{align}
Taking \( C > 0 \) so that \( 2 c_0/C \leq 1/2 \), we have
\begin{align}
\|w\|_{\varepsilon,S} \leq c \sqrt{\varepsilon},
\end{align}
where
\begin{align}
\|w\|_{\varepsilon,S} := \sqrt{\varepsilon} \|\nabla w\|_{L^2(S)} + \|w\|_{L^2(S)}.
\end{align}

We summarize this convergence result in the following theorem:

\begin{theorem}\label{thm_est_w}
Assume that \eqref{assump1} holds and that
the limit solution \( u^0 \), i.e., \( f \), is smooth as much as needed. Then, we have
\begin{align}\label{thm_est_w_line}
\left\| u - u^0 - \bar{\theta}\, \frac{\eta_1 - \eta}{\omega} - \tilde{\theta} \, \frac{\eta - \eta_0}{\omega} \right\|_{\varepsilon,S} \leq c \sqrt{\varepsilon}, 
\end{align}
for a constant $c>0$ depending on the data, but independent of $\ep$.
\end{theorem}

\subsection{Corner Boundary Layer Correctors (CBLs) on a Convex Polygonal Domain}\label{sec_bl2}

We now extend the convergence result from Theorem \ref{thm_est_w} to a general convex polygonal domain, as described in the equation (\ref{rd_2d}). 
This generalization proceeds in two steps: first, we apply the result obtained on a sectorial domain to a triangular domain; then, using the analysis on the triangular setting, we extend the result to arbitrary convex polygonal domains. 
\smallskip

\noindent\textbf{CBLs \(\theta_i\) at vertices \(P_i\), \(i=1,2,3\), on a triangular domain}

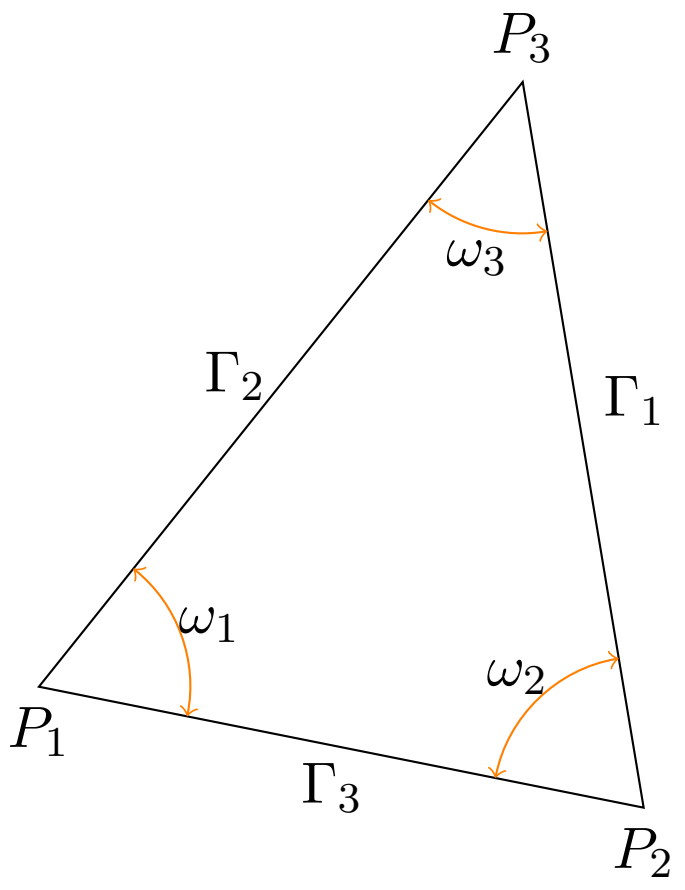
\begin{figure}
{\small 
\begin{tikzpicture}[scale=0.8]
\draw (0,0) coordinate (p1) node[anchor=north]{$P_1$}  
  -- (5,-1) coordinate (p2) node[anchor=north]{$P_2$}
  -- (4,5) coordinate (p3) node[anchor=south]{$P_3$}
  -- cycle
      pic["$\omega_1$", draw=orange, <->, angle eccentricity=1.2, angle radius=1cm]
    {angle=p2--p1--p3}
      pic["$\omega_2$", draw=orange, <->, angle eccentricity=1.2, angle radius=1cm]
    {angle=p3--p2--p1}
      pic["$\omega_3$", draw=orange, <->, angle eccentricity=1.2, angle radius=1cm]
    {angle=p1--p3--p2}
    (1.2,2.2) node[above right]  {$\Gamma_2$}
    (4.5,2.0) node[above right]  {$\Gamma_1$}
    (2,-1.2) node[above right]  {$\Gamma_3$};
        \end{tikzpicture}}
        \caption{Triangle domain}\label{tri_dom}
\end{figure}

We begin by investigating the reaction-diffusion equation (\ref{rd_2d}) when the domain \(\Omega\) is enclosed by a triangle with vertices \(P_i = (x_i,y_i)\) and edges \(\Gamma_i\), \(i=1,2,3\) (see Figure \ref{tri_dom}). 
The boundaries \(\Gamma_i\) of the triangle with vertices \(P_i = (x_i,y_i)\), \(i = 1,2,3\), are defined as 
\begin{align}
\Gamma_i = \{ (x,y) \mid a_i x + b_i y + c_i = 0 \}.
\end{align}

To understand the solution behavior near the vertices, 
we introduce polar coordinates centered at the vertices \( (x_i,y_i) \), \( i=1,2,3 \):
\begin{align}
x &= x_i + r_i \cos s_i, \quad
y = y_i + r_i \sin s_i, \quad
\alpha_i \leq s_i \leq \beta_i, \quad \text{with } \beta_i = \omega_i + \alpha_i, \quad r_i \geq 0.
\end{align}

Let the limit solution \(u^0\) be considered as a smooth extension over the sector domain \(S_i\), where
\begin{align}
S_i = \{ (r_i, s_i) \mid 0 < r_i < R_i,\ \alpha_i < s_i < \beta_i \}, \quad \text{with } \beta_i = \omega_i + \alpha_i,\quad i=1,2,3.
\end{align}
As we focus on the analysis near each corner and only on two sides around the corner, no information is required on the remaining side, that is, at $r= R$ on the sector $S$ as in Section \ref{S.onS}. 
Thus, we assume here that \(u^0 = f = 0\) for \(r_i \geq R_i\) with 
\[
R_i > 2\max \{|\Gamma_1|, |\Gamma_2|, |\Gamma_3|\}.
\]

Now, we introduce an asymptotic expansion of $u$ in the form 
\begin{align}\label{decomp}
u  &
    \simeq 
    u^0 + (\theta_{1,r}  + \theta_{1,l})\rho_1 + (\theta_{2,r}+ \theta_{2,l})\rho_2 + (\theta_{3,r} + \theta_{3,l})\rho_3,           
\end{align}
where 
\begin{align}
\rho_i(x,y) = \frac{a_i x + b_i y + c_i}{a_i x_i + b_i y_i + c_i}, 
\end{align}
and the correctors near each vertex $P_i$, $1 \leq i \leq 3$, are given by 
\begin{align}
\theta_{i,r} &= -u^0\big|_{s_i = \alpha_i} \exp\left( \frac{r_i}{\sqrt{\ep}} (\alpha_i - s_i) \right) \frac{\beta_i - s_i}{\omega_i}, %
\quad
&
\theta_{i,l} &= -u^0\big|_{s_i = \beta_i} \exp\left( \frac{r_i}{\sqrt{\ep}} (s_i - \beta_i) \right) \frac{s_i - \alpha_i}{\omega_i}.
\end{align}
Thanks to \eqref{thm_est_w_line} in Theorem \ref{thm_est_w}, we see that 
\begin{align}\label{sec_est}
\left\| u - u^0 - \theta_{i,r} - \theta_{i,l} \right\|_{\ep, S_i} \leq c \sqrt{\ep},
\end{align}
on each sectorial domain $S_i$ near $P_i$, $1 \leq i \leq 3$.
Extending this local estimates, 
we state and prove the following convergence result in a triangular domain:

\begin{theorem}

We have the validity of our asymptotic expansion (\ref{decomp}) in the sense that 
\begin{align}\label{w_err}
\left\| u - u^0 - (\theta_{1,r} + \theta_{1,l}) \rho_1 - (\theta_{2,r} + \theta_{2,l}) \rho_2 - (\theta_{3,r} + \theta_{3,l}) \rho_3 \right\|_{\ep,\Omega} \leq c \sqrt{\ep},
\end{align}
for a constant $c>0$ depending on the data, but independent of $\ep$.
\end{theorem}

\begin{proof}
Using the function $ReLU$, $ReLU(x) = \max(0,x)$, 
we find that
\begin{align}
\begin{split}
&\left\|u - u^0 - (\theta_{1,r}  + \theta_{1,l})\rho_1 - (\theta_{2,r}+ \theta_{2,l})\rho_2 - (\theta_{3,r} + \theta_{3,l})\rho_3\right\|_{\ep,\Omega} \\
&\leq (\text{using that $\rho_1+\rho_2+\rho_3 = 1$}) \\
&\leq \sum_{i=1}^3\left\|(u - u^0 - \theta_{i,r}  - \theta_{i,l})\rho_i\right\|_{\ep,\Omega}\\
&\leq \sum_{i=1}^3\left\|(u - u^0 - \theta_{i,r}  - \theta_{i,l})ReLU(\rho_i)\right\|_{\ep,S_i} \\
&\leq (\text{using (\ref{sec_est})}) \leq c \sqrt{\ep}.
\end{split}
\end{align}
\end{proof}

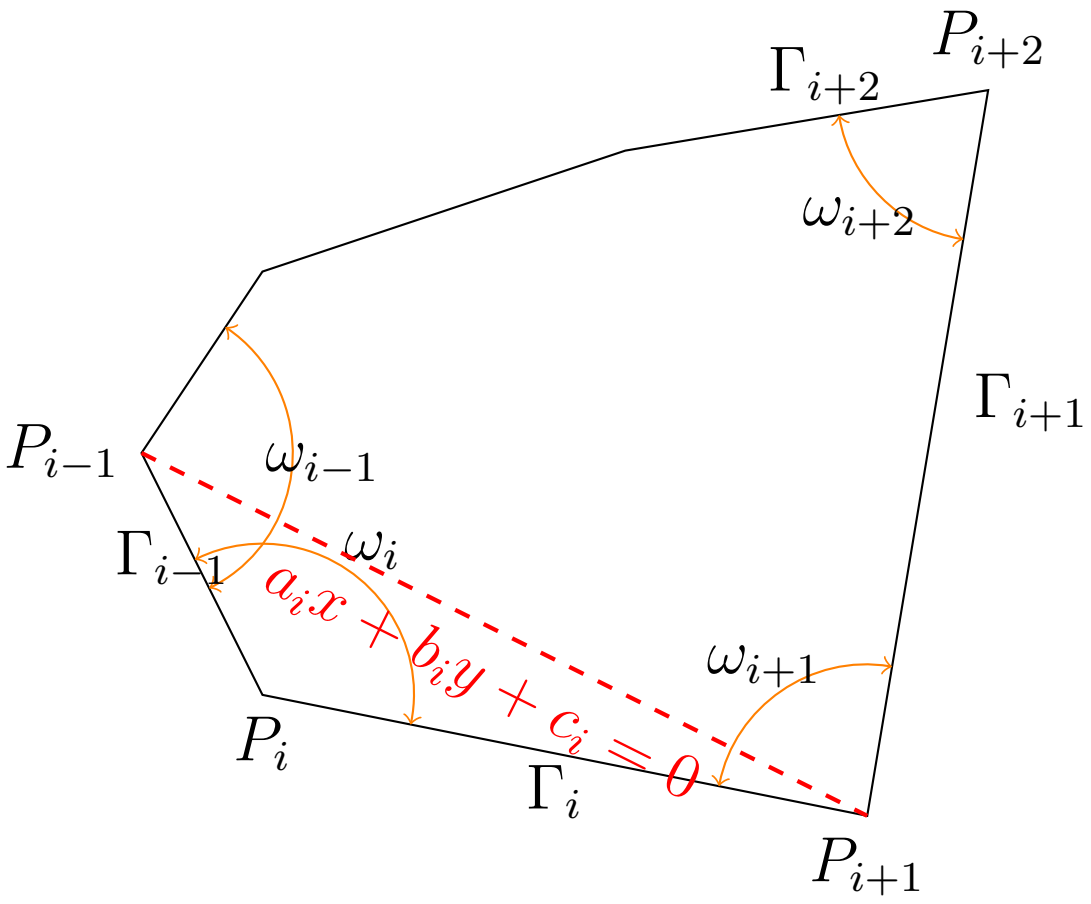
\begin{figure}
 \begin{tikzpicture}[scale=0.8]
\draw (0,0) coordinate (p1) node[anchor=north]{$P_i$}  
  -- (5,-1) coordinate (p2) node[anchor=north]{$P_{i+1}$}
  -- (6,5) coordinate (p3) node[anchor=south]{$P_{i+2}$}
  -- (3,4.5) coordinate (p4)
  -- (0,3.5) coordinate (p5)
  -- (-1,2) coordinate (p6) node[anchor=east]{$P_{i-1}$}
  -- cycle;

\path 
      pic["$\omega_i$", draw=orange, <->, angle eccentricity=1.2, angle radius=1cm]
    {angle=p2--p1--p6}
      pic["$\omega_{i+1}$", draw=orange, <->, angle eccentricity=1.2, angle radius=1cm]
    {angle=p3--p2--p1}
      pic["$\omega_{i+2}$", draw=orange, <->, angle eccentricity=1.2, angle radius=1cm]
    {angle=p4--p3--p2}
      pic["$\omega_{i-1}$", draw=orange, <->, angle eccentricity=1.2, angle radius=1cm]
    {angle=p1--p6--p5};

\node at (-1.4,0.7) [above right]  {$\Gamma_{i-1}$};
\node at (5.7,2.0) [above right]  {$\Gamma_{i+1}$};
\node at (2,-1.2)  [above right]  {$\Gamma_i$};
\node at (4,4.7)   [above right]  {$\Gamma_{i+2}$};

\draw[dashed, red, thick] (p6) -- (p2) 
  node[midway, below, sloped] {$a_i x + b_i y + c_i = 0$};

\end{tikzpicture}
\caption{Convex polygonal domain with the line $a_i x + b_i y + c_i = 0$ passing through $P_{i-1}$ and $P_{i+1}$, but not through the vertex $P_i$}
\label{poly_dom_fig}
\end{figure}

\noindent\textbf{CBLs $\theta_i$ at vertices $P_i$, $i=1,\cdots,N$, on a convex polygonal domain}\\
We now consider the equation (\ref{rd_2d}) in a convex polygonal domains $\Omega$ with vertices $P_i$, $1 \leq i \leq N$. 
As appearing in Figure \ref{poly_dom_fig}, we see that 
the line $a_i x + b_i y + c_i=0$, connecting two distinct vertices \(P_{i-1}, P_{i+1}\), 
does not pass through vertex \(P_i=(x_i,y_i)\).

We introduce an asymptotic expansion of $u$ in the form, 
\begin{align}\label{decomp_n_gon}
    u 
        \simeq 
            u^0 + \sum_{i=1}^N \theta_{i}ReLU(\rho_i),
\end{align}
where 
\begin{align}\label{e:rho}
\rho_i(x,y) &= \frac{ a_i x + b_i y + c_i}{a_i x_i + b_i y_i + c_i},
\end{align}
and the correctors near each vertex $P_i$, $1 \leq i \leq N$, are defined by 
\begin{align}
\theta_i & = \theta_{i,r}  + \theta_{i,l},\\
\theta_{i,r} &= -u^0\big|_{s_i=\alpha_i}\exp\Big(\frac{r_i}{\sqrt{\ep}} (\alpha_i-s_i)\Big)\frac{\omega_i+\alpha_i-s_i}{\omega_i},\label{ir1}\\
\theta_{i,l} &= -u^0\big|_{s_i=\omega_i+\alpha_i}\exp\Big(\frac{r_i}{\sqrt{\ep}} (s_i-\omega_i-\alpha_i)\Big)\frac{s_i-\alpha_i}{\omega_i}.\label{il1}
\end{align}

Extending the analysis on a triangle domain,   
we state and prove the following convergence result in a  convex polygonal domains $\Omega$ with vertices $P_i$, $1 \leq i \leq N$.

\begin{theorem}\label{t:poly}

We have the validity of our asymptotic expansion (\ref{decomp_n_gon}) in the sense that
\begin{align}\label{w_err2}
\left\|u - u^0 - \sum_{i=1}^N \theta_{i}ReLU(\rho_i)\right\|_{\ep,\Omega} \leq  c \sqrt{\ep},
\end{align}
for a constant $c>0$ depending on the data, but independent of $\ep$.
\end{theorem}

\begin{proof}
We first write
\begin{align}
u - u^0 -\sum_{i=1}^N \theta_{i}ReLU(\rho_i) = I_1 + I_2,
\end{align}
where
\begin{align}
I_1 &= \sum_{i=1}^N(u - u^0 - \theta_{i,r}  - \theta_{i,l})ReLU(\rho_i), %
\quad 
&
I_2 &= (u - u^0)\Psi,
\end{align}
with
\begin{align}
\Psi(x,y) = 1 - \sum_{i=1}^N ReLU(\rho_i).
\end{align}
The estimate (\ref{sec_est}) implies that 
\begin{align}
\|I_1\|_{\ep,\Omega} \leq \sum_{i=1}^N\left\|(u - u^0 - \theta_{i,r}  - \theta_{i,l})ReLU(\rho_i)\right\|_{\ep,S_i}
 \leq c\sqrt{\ep}.
\end{align}

To estimate $I_2$, we use (\ref{rd_2d}) and $u^0 = f$, and write
\begin{align}
 - \ep\Delta (u-u^0) + u-u^0 = \ep\Delta u^0.
\end{align}
Multiplying by $(u-u^0)\Psi^2$ and integrating over $\Omega$,  we find that
\begin{align}
 - \int_{\Omega}\ep\Delta (u-u^0) (u-u^0)\Psi^2 + \int_{\Omega}(u-u^0)^2\Psi^2 = \ep\int_{\Omega}\Delta u^0(u-u^0)\Psi^2.
\end{align}
Since $\Psi|_{\partial\Omega} = 0$, integrating by parts, we deduce that
\begin{align}
\begin{split}
  &J := \ep\int_{\Omega}|\nabla(u - u^0)|^2\Psi^2  + \int_{\Omega}(u-u^0)^2\Psi^2 \\
  &\quad = \ep\int_{\Omega}\Delta u^0(u-u^0)\Psi^2 - \ep\int_{\Omega}\nabla (u-u^0)\cdot\nabla(\Psi^2)(u-u^0) \\
  &\quad\leq \ep\left| \int_{\Omega} (2\Psi)\nabla (u-u^0) \cdot\nabla\Psi(u-u^0)\right| + c\ep \int_{\Omega}|u-u^0|\Psi^2\\
  &\quad\leq (\text{using that $\|u\|_{L^2(\Omega)}\leq c$}) \\
 &\quad \leq \frac{J}{2} + c\ep\int_{\Omega}(u - u^0)^2|\nabla\Psi|^2 + c\ep^2 \leq \frac{J}{2} + c\ep,
\end{split}
\end{align}
and thus
\begin{align}
\begin{split}
\|I_2\|_{\ep,\Omega}^2 &\leq \ep\int_{\Omega}|\nabla((u - u^0)\Psi)|^2  + \int_{\Omega}(u-u^0)^2\Psi^2 \\
&\leq c\ep\int_{\Omega}|\nabla(u - u^0)|^2\Psi^2  + c\ep\int_{\Omega}(u - u^0)^2|\nabla\Psi|^2  +  \int_{\Omega}(u-u^0)^2\Psi^2 \\
&\leq cJ + c\ep \leq c\ep.
\end{split}
\end{align}
Hence, $\|I_1\|_{\ep,\Omega} + \|I_2\|_{\ep,\Omega} \leq c\sqrt{\ep}$ and this completes the proof.

\end{proof}

\section{Numerical experiments}\label{sec_numer}

The main focus of this article is to construct a semi-analytic PINN prediction to the solution of (\ref{rd_2d}) in a convex polygonal domain especially when the diffusivity parameter $\ep$ is small. 
Toward this end, we first briefly recall the conventional PINNs in Section \ref{overview_pinn}. 
We build a version of semi-
analytic PINNs, called sl-PINN, by using the asymptotic expansion of the diffusive solution introduced in the previous section, Section \ref{sec_bl1}. 
The detailed
construction of our sl-PINNs appears below in the following Sections \ref{S.slPINN}.

To compare the performance of PINNs and our new sl-PINNs, 
we use for both methods a two-layer neural network, which offers computational efficiency while providing accurate numerical approximations. 
For all the numerical experiments performed in this article below, we use the following setting, if not specified:
\begin{enumerate}
\item Number of epochs: EPOCHS = 10,000. %
\item Number of neurons: n = 32.
\item Number of collocation points to evaluate the loss: $M$, specified in the experiments.
\item Loss function: the mean squared error, such as MSELoss in PyTorch. 
\item Optimizer: LBFGS in PyTorch.
\end{enumerate}

\subsection{Overview of Conventional PINNs}\label{overview_pinn}
Physics-Informed Neural Network (PINN) method is a neural network-based approach for solving partial differential equations (PDEs) by embedding physical constraints directly into the training process. This is accomplished by constructing a composite loss function that combines different sources of information: 

\begin{itemize}
    \item \textbf{Data Loss:} Penalizes the deviation between the network's predictions and known observational data.
    \item \textbf{Physics Loss:} Enforces the governing PDE by applying differential operators to the network output and measuring the residuals.
    \item \textbf{Boundary/Initial Condition Loss:} Ensures that the predicted solution adheres to prescribed boundary and initial conditions.
\end{itemize}

The overall loss function is typically formulated as 

\begin{equation}\label{bal_loss}
\mathcal{L}(\Theta) = \lambda_d \mathcal{L}_d(\Theta) + \lambda_p \mathcal{L}_p(\Theta) + \lambda_b \mathcal{L}_b(\Theta),
\end{equation}

where 
\begin{itemize}
    \item $\mathcal{L}_d(\Theta)$ represents the data loss,
    \item $\mathcal{L}_p(\Theta)$ is the physics-based residual loss,
    \item $\mathcal{L}_b(\Theta)$ enforces the boundary conditions,
    \item $\lambda_d$, $\lambda_p$, and $\lambda_b$ are weights that control the relative importance of each term.
\end{itemize}
Then the set of learning parameters $\Theta$ for the PINN prediction $u_\Theta$ is determined by minimizing the loss function, and hence we obtain a desired prediction $u_\Theta$ of the problem under consideration. 
The PINNs are especially useful in cases involving complex domains or limited data availability, where traditional numerical solvers may be inefficient or inapplicable.

Concerning our model problem (\ref{rd_2d}),  
we construct the PINN solution $u_\Theta$, involved in a two-layer neural network $\hat{u}$, that  %
satisfies the zero boundary condition. 
More precisely, e.g., in a rectangular domain $\Omega = (0, 1)\times(0, 1)$, we set   
\begin{align}\label{pinn_1}
    u_\Theta(x, y; \Theta) = x(1 - x)\, y(1 - y)\, \hat{u}(x, y; \Theta).
\end{align}
Hence, in our simulations below in a polygonal domain, 
$u_\Theta|_{\partial \Omega} = 0$ and  
the loss function simplifies to the Physics Loss given by  
\begin{equation}\label{e:PINN_loss_p}
\mathcal{L}(\Theta) = 
\mathcal{L}_p(\Theta) = \frac{1}{M} \sum_{j=1}^{M} 
    \left( 
    -\ep \Delta u_\Theta(x_j, y_j)
    + u_\Theta(x_j, y_j) - f(x_j, y_j) \right)^2.
\end{equation}
To ensure the network satisfies the reaction-diffusion equation, we define the physics loss over $M$ collocation points $(x_j, y_j)$ in $\Omega$.

\subsection{Singular Layer PINNs (sl-PINN)}\label{S.slPINN}

Aiming to construct a semi-analytic sl-PINNs for (\ref{rd_2d}) at a small diffusivity $\ep$, 
we infer from the boundary layer analysis in Theorem \ref{t:poly} that  
\begin{align}\label{decomp_n_gon}
u = u^0 + \sum_{i=1}^N \theta_{i} \, ReLU(\rho_i) + \mathcal{O}(\sqrt{\ep}),
\end{align}
where $\mathcal{O}(\sqrt{\ep})$ is a smooth funtion in $\Omega$ satisfying  $\|\mathcal{O}(\sqrt{\ep})\|_{\ep,\Omega} \leq c\sqrt{\ep}$. 
Thanks to the explicit construction of our asymptotic expansion in (\ref{decomp_n_gon}), it is easy to verify that $u|_{\partial\Omega}=0$.

Using the analytic result (\ref{decomp_n_gon}),  
we propose the neural net approximations $\tilde{u}_\Theta = \tilde{u}_\Theta(x,y; \Theta)$ in the form,
\begin{align}\label{u_tilde_poly1} 
\widetilde{u}_\Theta(x,y; \Theta) 
    &= \hat{u}({ x,y}; \Theta) + \sum_{i=1}^N \theta_{i}(x, y) ReLU(\rho_i(x, y)),    
\end{align}
where $\hat{u}$ and $\theta_{i}$'s are defined by 
\begin{subequations} 
\begin{align}
\hat{u}({ x,y}; \Theta) & = \sum_{j=1}^n c_j\sigma(w_{1j} x + w_{2j} y + b_j),\\
\theta_i (x, y) & = \theta_{i,r} (x, y) + \theta_{i,l} (x, y) \text{ with}\\
\theta_{i,r} (x, y) &= -\hat{u}(x_i+r_i\cos \alpha_i,y_i+r_i\sin \alpha_i)\exp\Big(\frac{r_i}{\sqrt{\ep}} (\alpha_i-s_i)\Big)\frac{\omega_i+\alpha_i-s_i}{\omega_i},\\
\theta_{i,l} (x, y) &= -\hat{u}(x_i+r_i\cos (\omega_i+\alpha_i),y_i+r_i\sin (\omega_i+\alpha_i))\exp\Big(\frac{r_i}{\sqrt{\ep}} (s_i-\omega_i-\alpha_i)\Big)\frac{s_i-\alpha_i}{\omega_i}.
\end{align}
In addition, we set
\begin{align}
r_{i} = \sqrt{(x-x_i)^2 + (y-y_i)^2},\ 
s_{i} = \operatorname{atan2}(y-y_i,x-x_i), 
\end{align}
\end{subequations} 
and the $\rho_i$'s are as in (\ref{e:rho}). 
The neural network $\hat{u} = \hat{u}(x,y; \Theta)$ has $n$-number of neurons and the network parameters denoted by 
$$
\Theta = (w_{11}, \cdots, w_{1n}, 
        w_{21}, \cdots, w_{2n}, 
        b_{1 }, \cdots, b_{ n}, 
        c_{1 }, \cdots, c_{n}
        ),
$$
and the logistic sigmoid function $\sig$ below is used as an activation function,
\begin{equation}\label{e:sigmoid}
    \sigma(s) 
        =
            1/(1 + e^{-s}).
\end{equation}

\subsection{Comparison between PINNs and sl-PINN}\label{S.COMP}
To evaluate the performance of PINNs and sl-PINNs, we consider the problem  (\ref{rd_2d}) in a various 
polygonal domains, including triangular, rectangular, quadrilateral, and pentagonal domains, for which the exact solution, denoted by $u_{EX}$, is available for various choices of the data $f$. 
For example, when the domain is a
rectangle $ \Omega=(0,1)\times(0,1)$ and the external force $f$ is given by $f = \sin(\pi y)$, the exact solution to (\ref{rd_2d}) is given by  
\begin{align}\label{sol_2d_rec}
u_{EX} = \frac{\sin(\pi x)}{\pi^2\ep+1}\left(1 - \frac{e^{-y\sqrt{\pi^2+\frac{1}{\ep}}}+e^{-(1-y)\sqrt{\pi^2+\frac{1}{\ep}}}}{1+e^{-\sqrt{\pi^2+\frac{1}{\ep}}}}\right).
\end{align}

In the comparisons below, we use the relative errors for the predicted solution $u_\Theta$ (and analogously for $\widetilde{u}_\Theta$) are defined by
\begin{align}
\text{Relative } L^2 \text{ error} &= 
\frac{
\left( \frac{1}{M} \sum_{j=1}^{M} \left( u_\Theta(x_j, y_j) - u_{\text{EX}}(x_j, y_j) \right)^2 \right)^{1/2}
}{
\left( \frac{1}{M} \sum_{j=1}^{M} \left( u_{\text{EX}}(x_j, y_j) \right)^2 \right)^{1/2}
}, \\
\text{Relative } L^\infty \text{ error} &= 
\frac{
\max\limits_{1 \le j \le M} \left| u_\Theta(x_j, y_j) - u_{\text{EX}}(x_j, y_j) \right|
}{
\max\limits_{1 \le j \le M} \left| u_{\text{EX}}(x_j, y_j) \right|
}.
\end{align}

\begin{figure}
    \begin{subfigure}{0.7\textwidth}
        \centering
        \includegraphics[width=\linewidth]{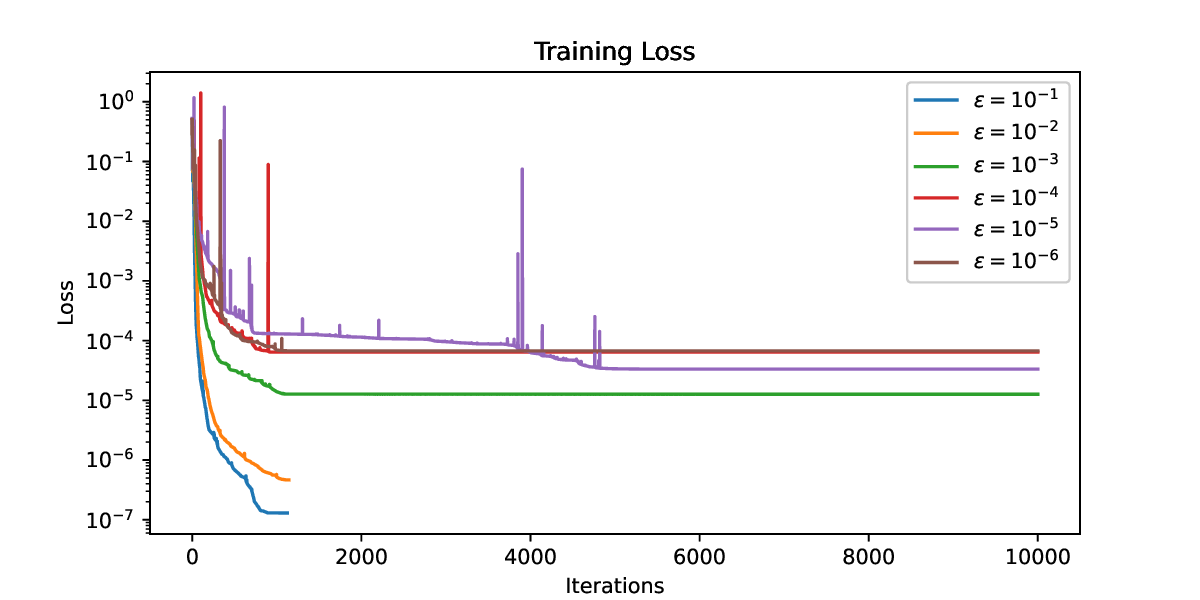}
        \caption{PINNs (\ref{pinn_1}), $u_\Theta$}
    \end{subfigure} 
    \begin{subfigure}{0.7\textwidth}
        \centering
        \includegraphics[width=\linewidth]{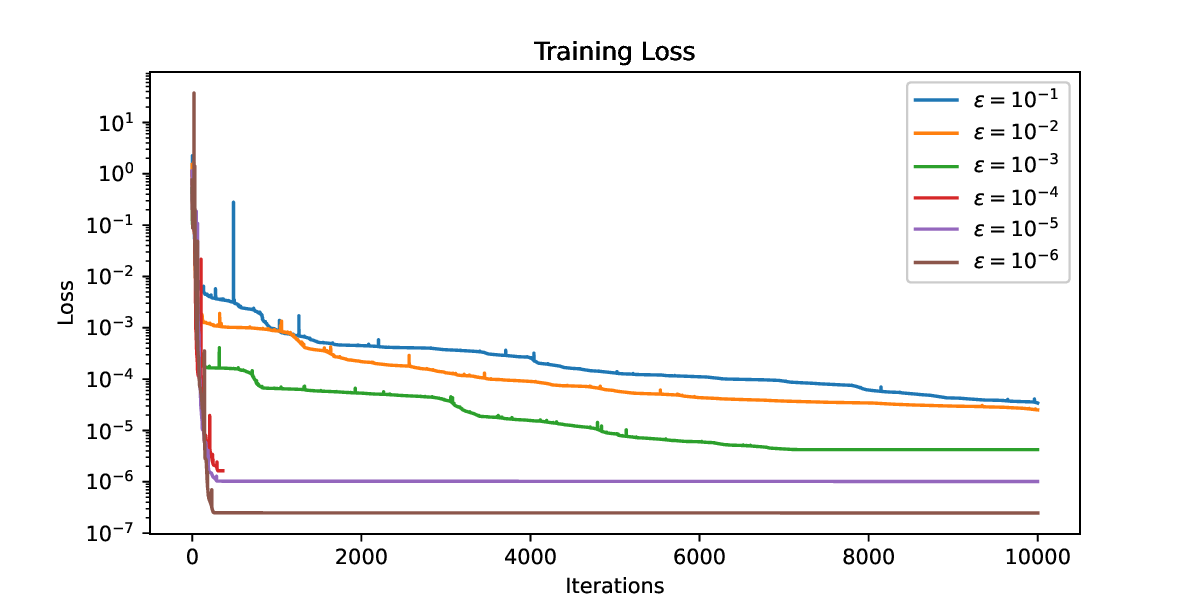}
        \caption{sl-PINNs (\ref{u_tilde_poly1}), $\widetilde{u}_\Theta$}
    \end{subfigure}
    \caption{The loss values $\mathcal{L}_p(\Theta)$ during the training process on the rectangular domain $(0,1)\times(0,1)$ for (\ref{rd_2d}) with $f=\sin(\pi x)$.}
    \label{plotloss2}
\end{figure}

Table~\ref{table1} reports the relative errors using $M = 2,304$ collocation points. 
The conventional PINN performs well for $\ep = 
10^{-1}$ and $10^{-2}$, but its accuracy deteriorates for smaller $\ep$ values  where the solution exhibits steep boundary layers. 
For such cases ($10^{-3} \leq \ep \leq  10^{-6}$), 
the sl-PINN achieves significantly smaller errors, reflecting its effectiveness in resolving steep gradients of solutions. 
This performance gap is also evident in the loss function  \( \mathcal{L}_p(\Theta) \) (Figure~\ref{plotloss2}), which converges to lower values for the method that achieves higher accuracy. Specifically, PINN attains smaller losses for \( \epsilon = 10^{-1} \) and \( 10^{-2} \), whereas sl-PINN does so for smaller \( \epsilon \).

\begin{figure}
    \centering
    \begin{subfigure}{0.95\textwidth}
        \centering
        \includegraphics[width=\linewidth]{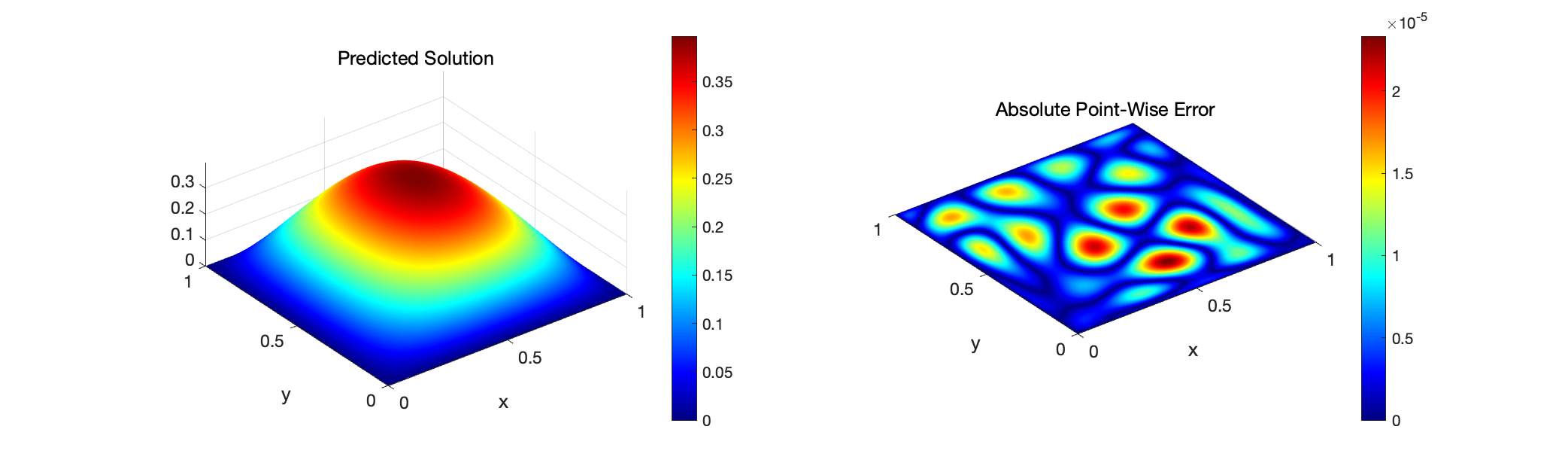}
        \caption{$\ep = 10^{-1}$}
    \end{subfigure}
        \begin{subfigure}{0.95\textwidth}
        \centering
        \includegraphics[width=\linewidth]{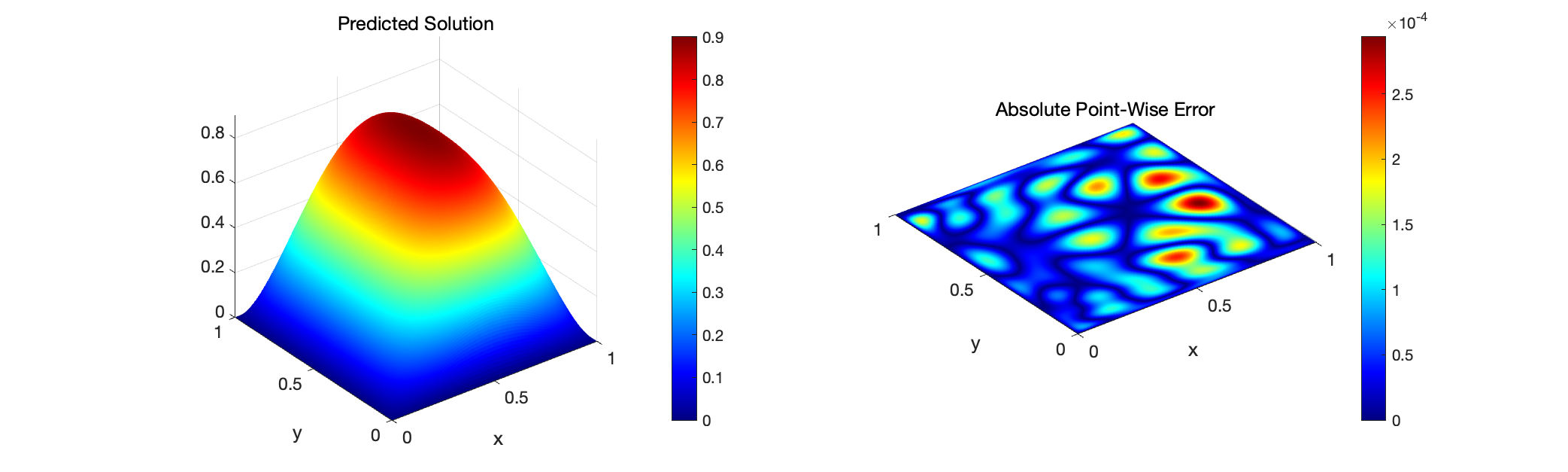}
        \caption{$\ep = 10^{-2}$}
    \end{subfigure}
    \begin{subfigure}{0.95\textwidth}
        \centering
        \includegraphics[width=\linewidth]{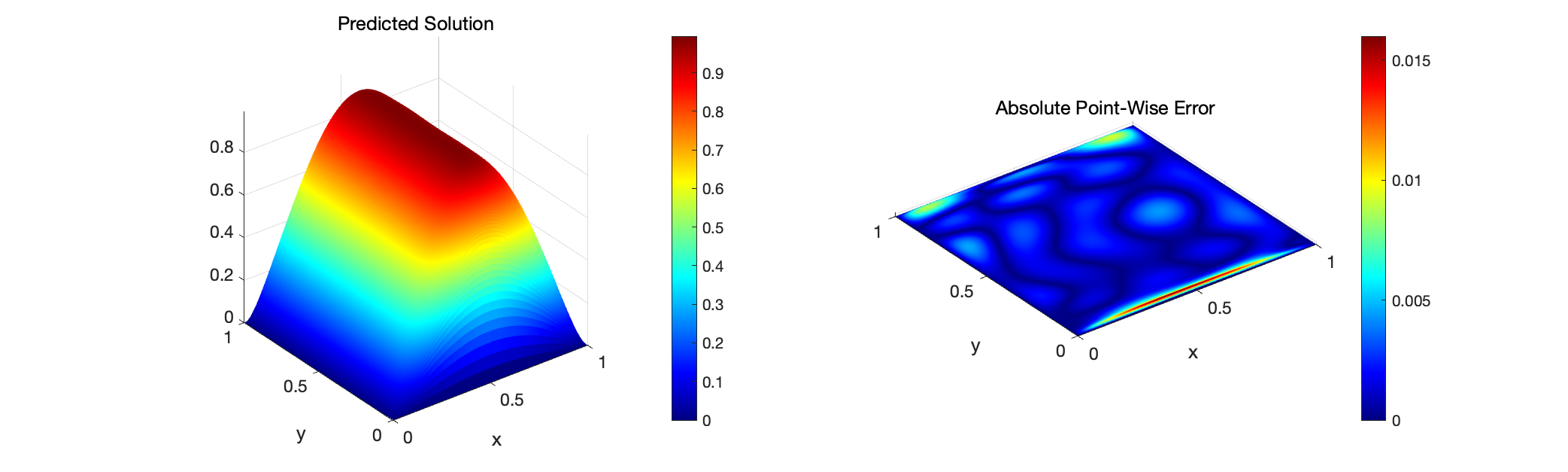}
        \caption{$\ep = 10^{-3}$}
    \end{subfigure}
        \begin{subfigure}{0.95\textwidth}
        \centering
        \includegraphics[width=\linewidth]{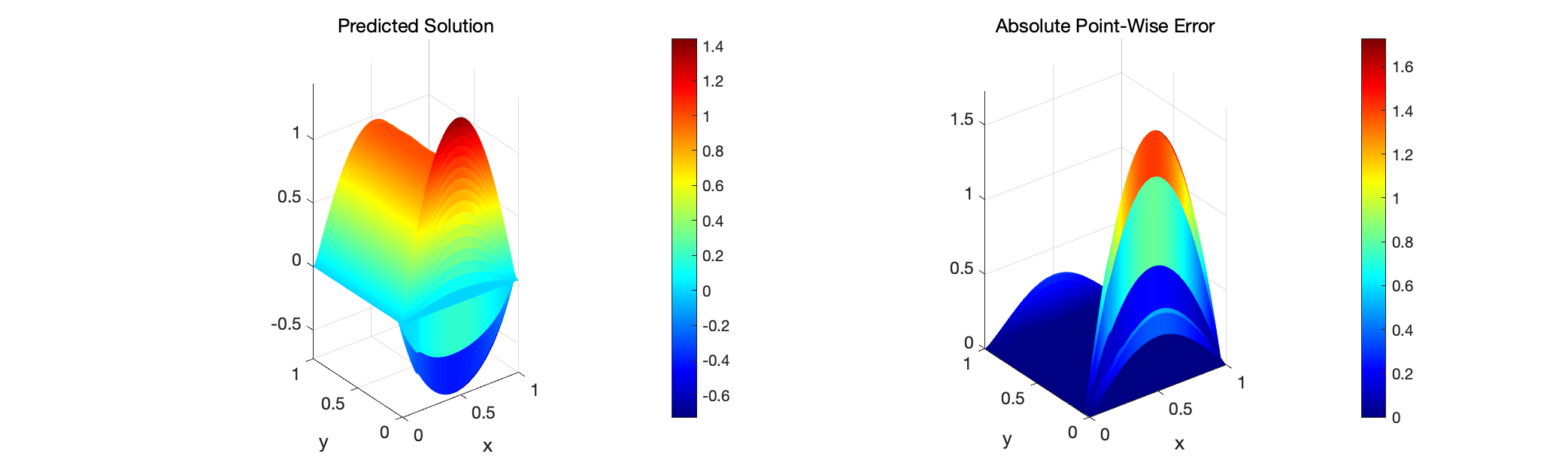}
        \caption{$\ep = 10^{-5}$}
    \end{subfigure}
    \caption{Surface plots of the solution $u$ to (\ref{rd_2d}) with $f=\sin(\pi x)$: PINN predictions $u_\Theta$ and absolute pointwise error $|u_\Theta-u_{EX}|$.}
    \label{expr1_surface_plots}
\end{figure}

\begin{figure}
    \centering
    \begin{subfigure}{0.95\textwidth}
        \centering
        \includegraphics[width=\linewidth]{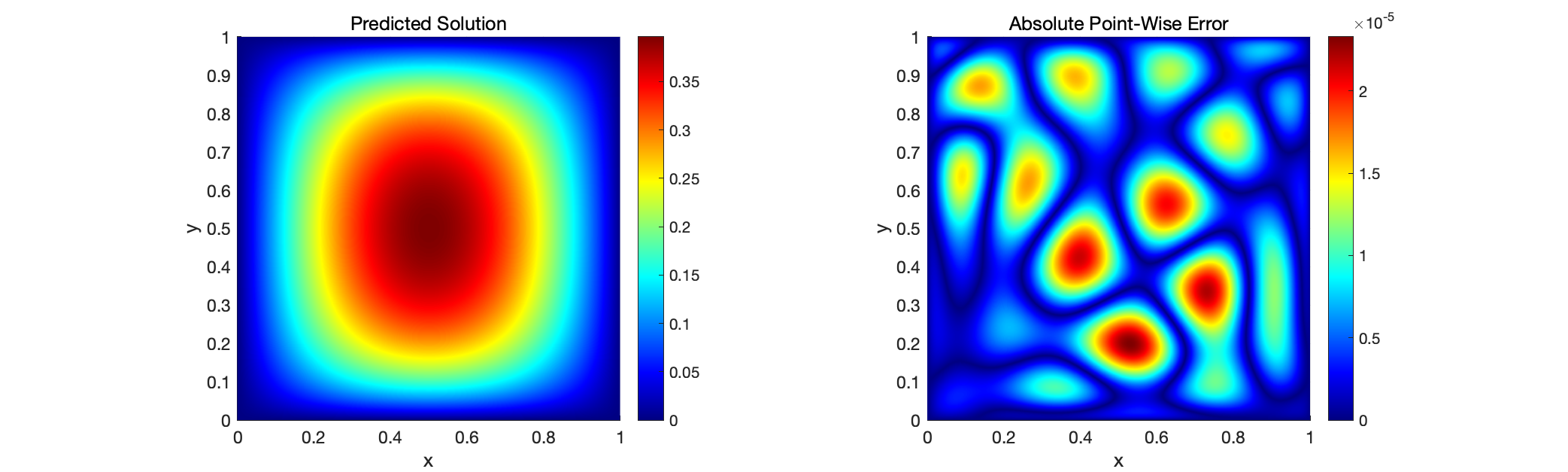}
        \caption{$\ep = 10^{-1}$}
    \end{subfigure}
        \begin{subfigure}{0.95\textwidth}
        \centering
        \includegraphics[width=\linewidth]{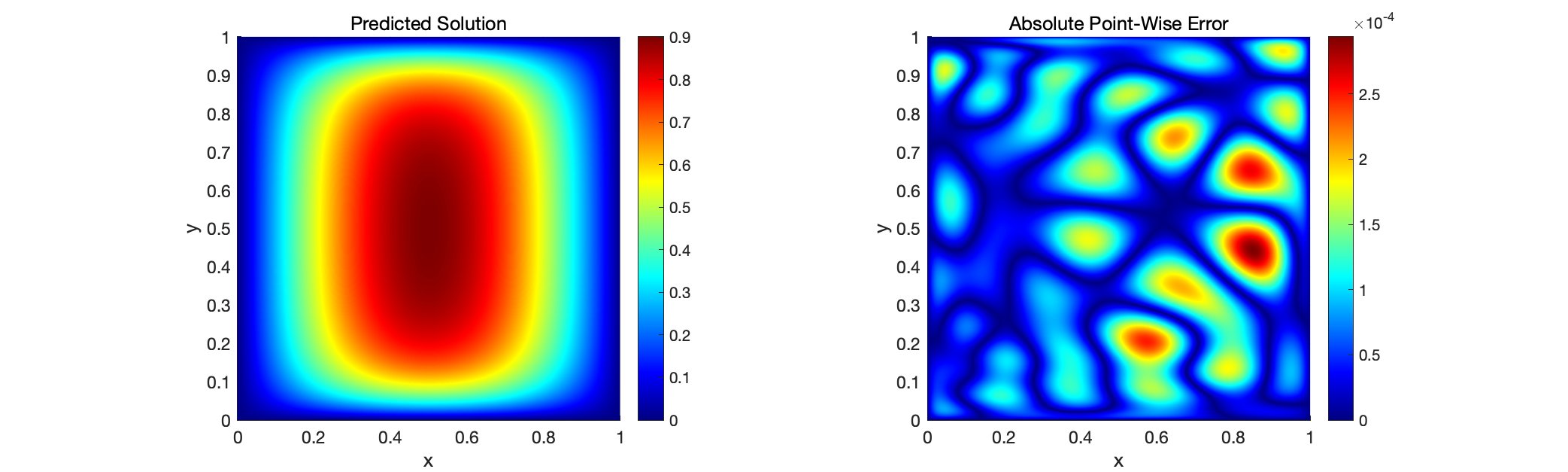}
        \caption{$\ep = 10^{-2}$}
    \end{subfigure}
    \begin{subfigure}{0.95\textwidth}
        \centering
        \includegraphics[width=\linewidth]{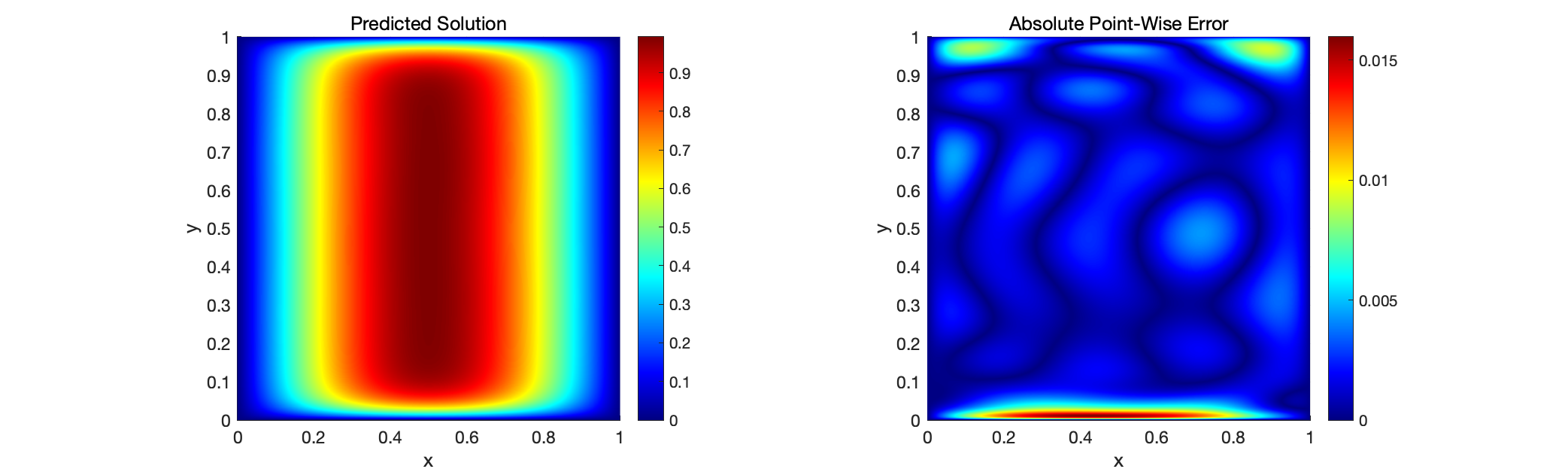}
        \caption{$\ep = 10^{-3}$}
    \end{subfigure}
        \begin{subfigure}{0.95\textwidth}
        \centering
        \includegraphics[width=\linewidth]{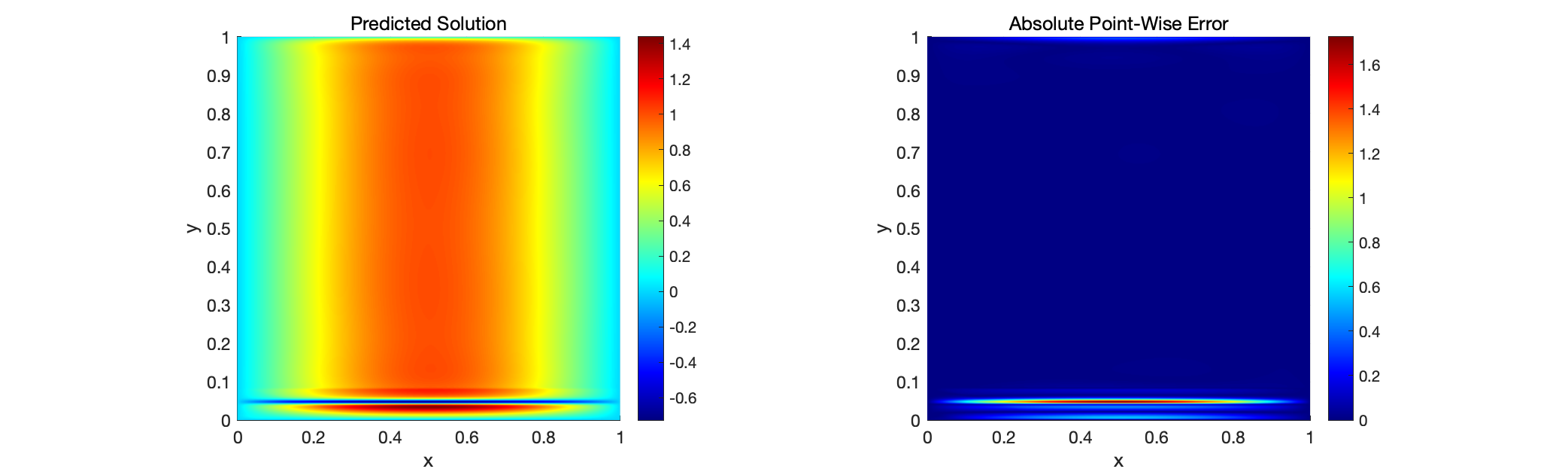}
        \caption{$\ep = 10^{-5}$}
    \end{subfigure}
    \caption{The x-y views for Figure \ref{expr1_surface_plots}.}
    \label{expr1_xy_plots}
\end{figure}

\begin{figure}
    \centering
    \begin{subfigure}{0.9\textwidth}
        \centering
        \includegraphics[width=\linewidth]{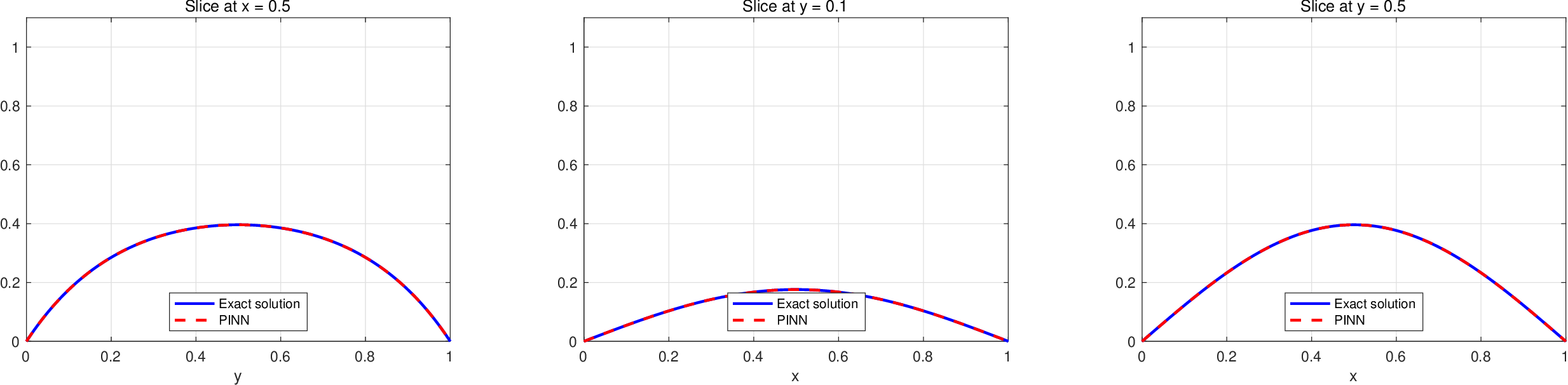}
        \caption{$\ep = 10^{-1}$}
    \end{subfigure}
    \vspace{1em}
    
        \begin{subfigure}{0.9\textwidth}
        \centering
        \includegraphics[width=\linewidth]{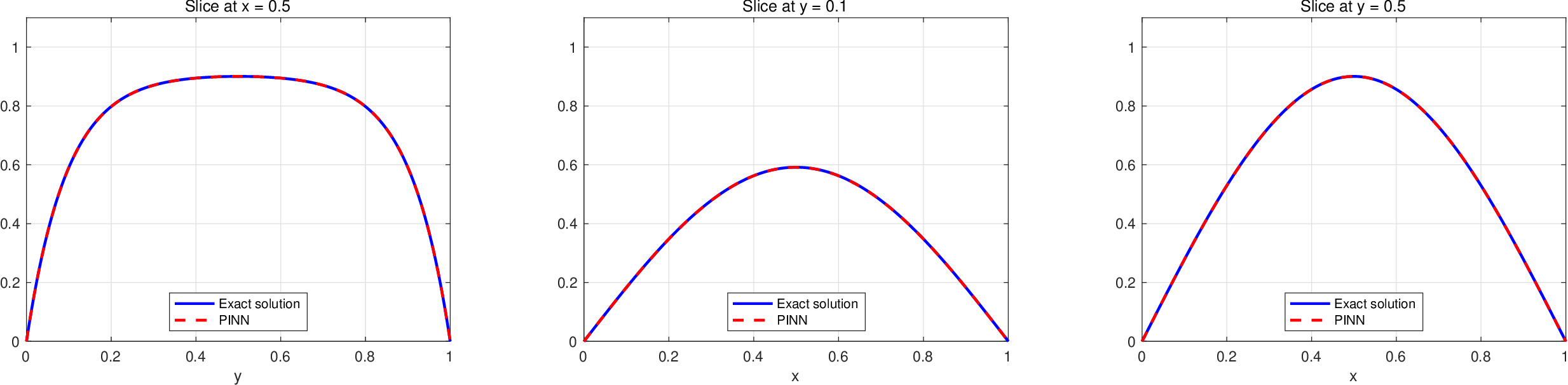}
        \caption{$\ep = 10^{-2}$}
    \end{subfigure}
    \vspace{1em}
    
    \begin{subfigure}{0.9\textwidth}
        \centering
        \includegraphics[width=\linewidth]{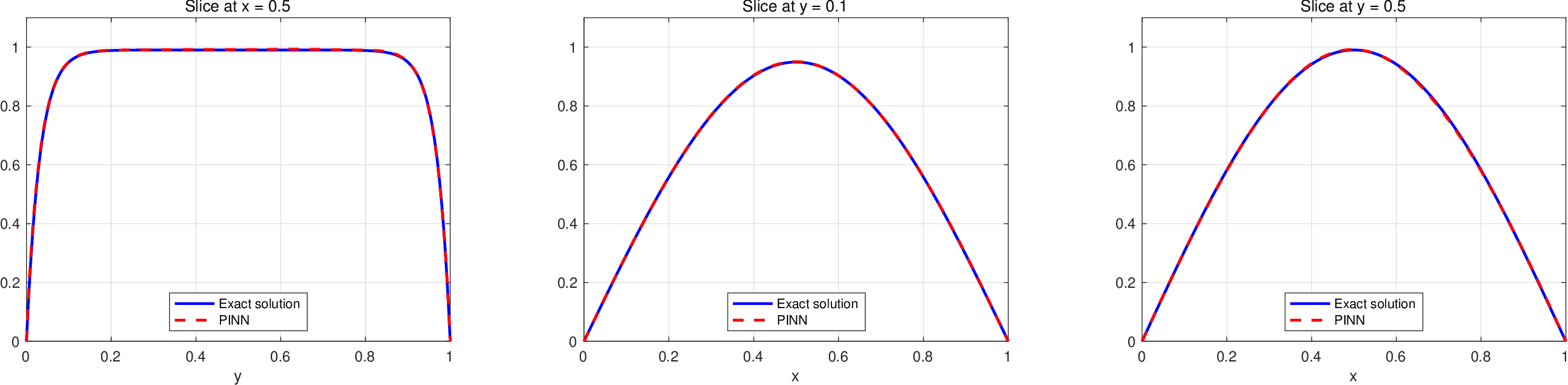}
        \caption{$\ep = 10^{-3}$}
    \end{subfigure}
    \vspace{1em}
    
    \begin{subfigure}{0.9\textwidth}
        \centering
        \includegraphics[width=\linewidth]{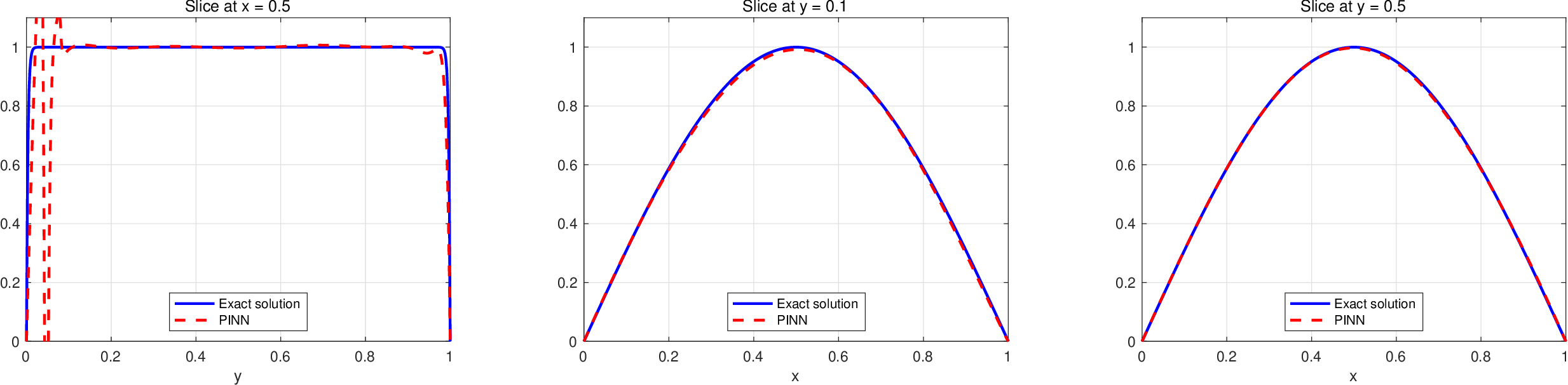}
        \caption{$\ep = 10^{-5}$}
    \end{subfigure}
        \caption{The slice views for Figure \ref{expr1_surface_plots}.}
    \label{expr1_slice_plots}
\end{figure}

\begin{figure}
    \centering
    \begin{subfigure}{0.95\textwidth}
        \centering
        \includegraphics[width=\linewidth]{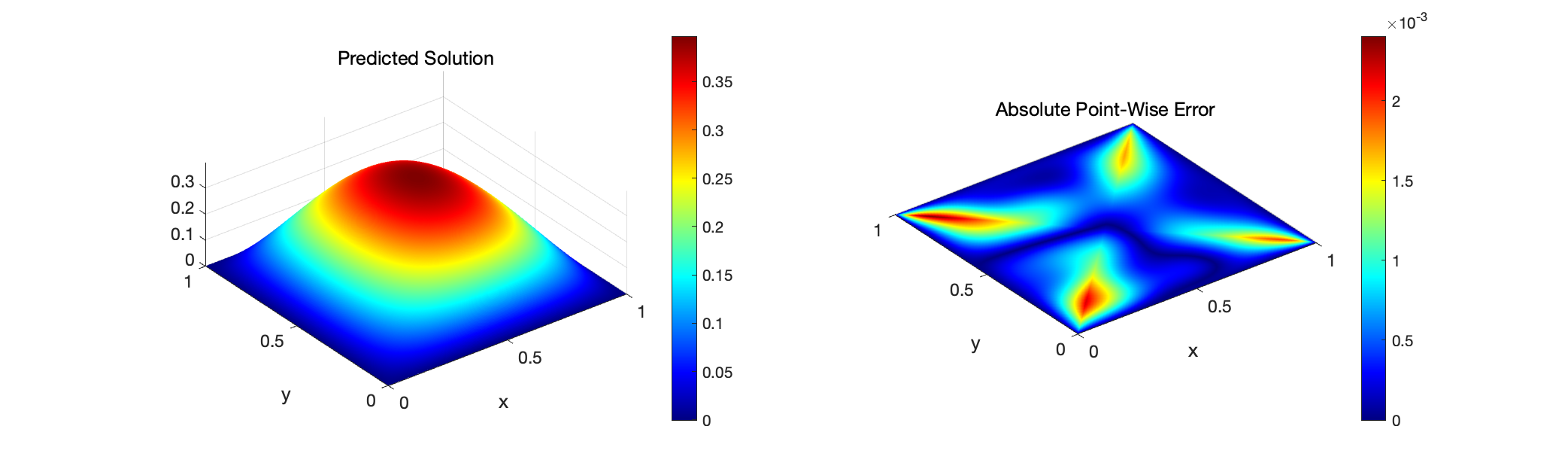}
        \caption{$\ep = 10^{-1}$}
    \end{subfigure}
        \begin{subfigure}{0.95\textwidth}
        \centering
        \includegraphics[width=\linewidth]{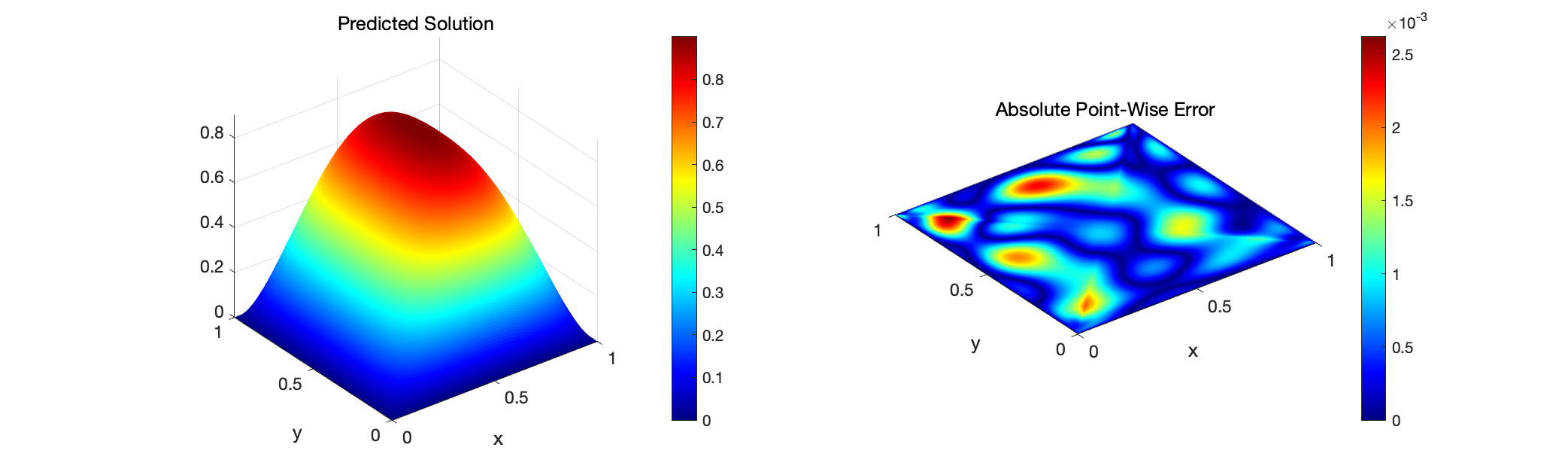}
        \caption{$\ep = 10^{-2}$}
    \end{subfigure}
    \begin{subfigure}{0.95\textwidth}
        \centering
        \includegraphics[width=\linewidth]{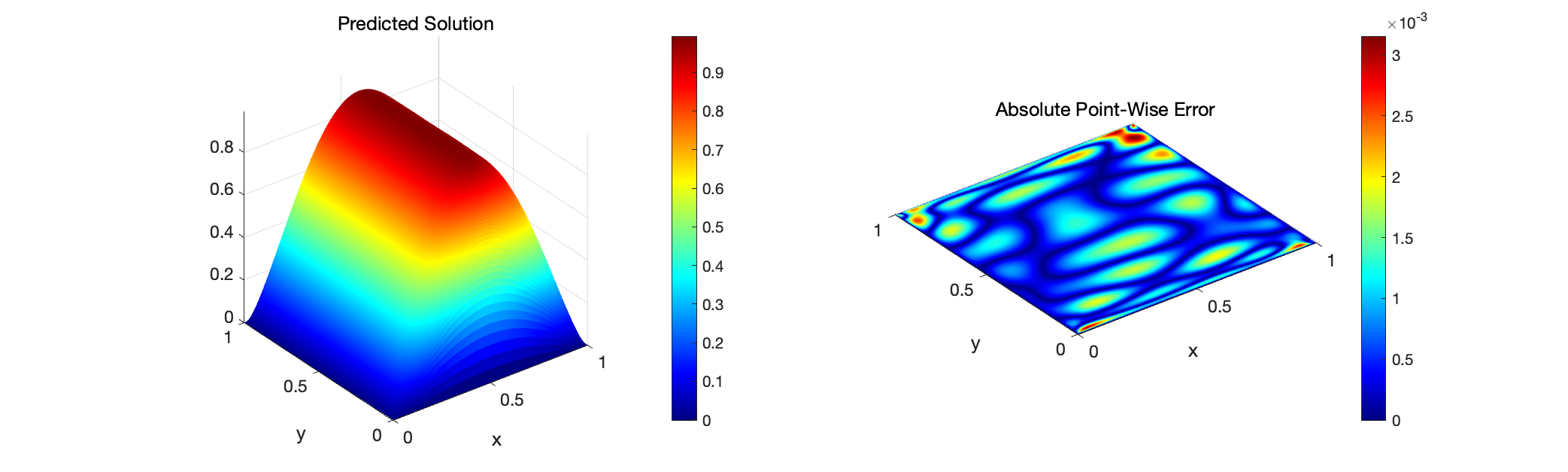}
        \caption{$\ep = 10^{-3}$}
    \end{subfigure}
        \begin{subfigure}{0.95\textwidth}
        \centering
        \includegraphics[width=\linewidth]{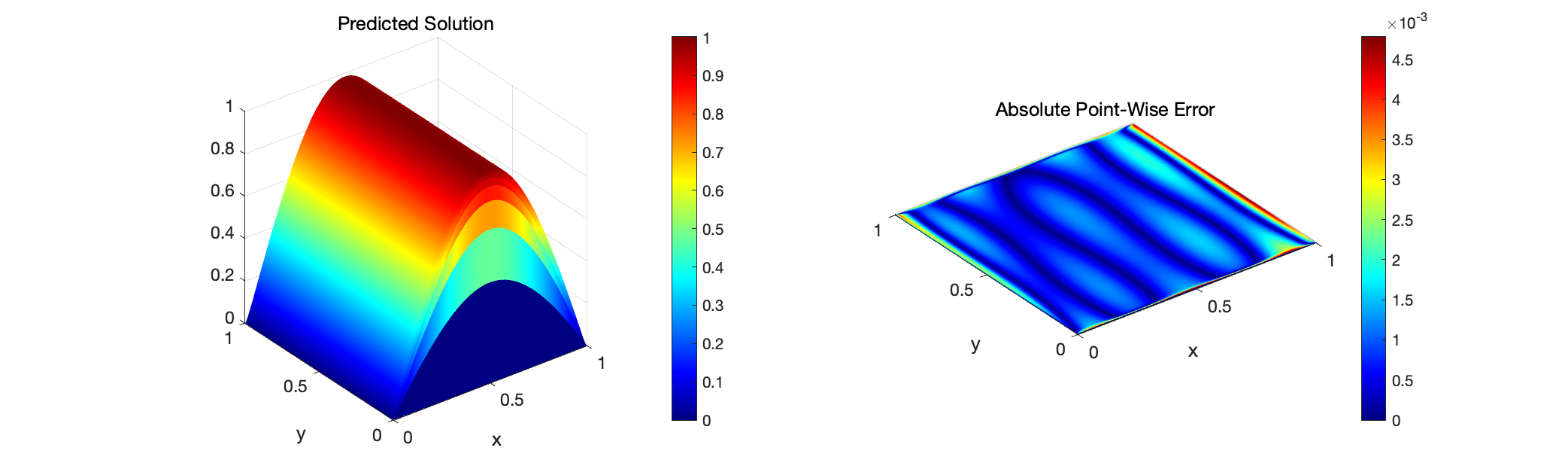}
        \caption{$\ep = 10^{-5}$}
    \end{subfigure}
    \caption{Surface plots of the solution $u$ to (\ref{rd_2d}) with $f=\sin(\pi x)$: sl-PINN predictions $\widetilde{u}_\Theta$ and absolute pointwise error $|\widetilde{u}_\Theta-u_{EX}|$.}
    \label{expr2_surface_plots}
\end{figure}

\begin{figure}
    \centering
    \begin{subfigure}{0.95\textwidth}
        \centering
        \includegraphics[width=\linewidth]{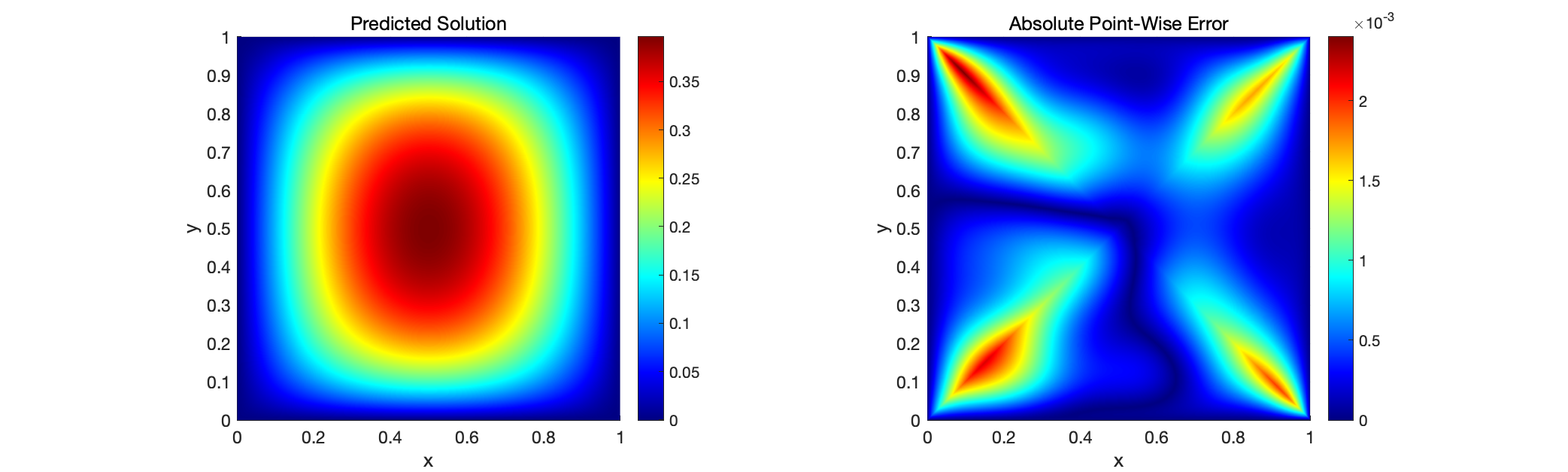}
        \caption{$\ep = 10^{-1}$}
    \end{subfigure}
        \begin{subfigure}{0.95\textwidth}
        \centering
        \includegraphics[width=\linewidth]{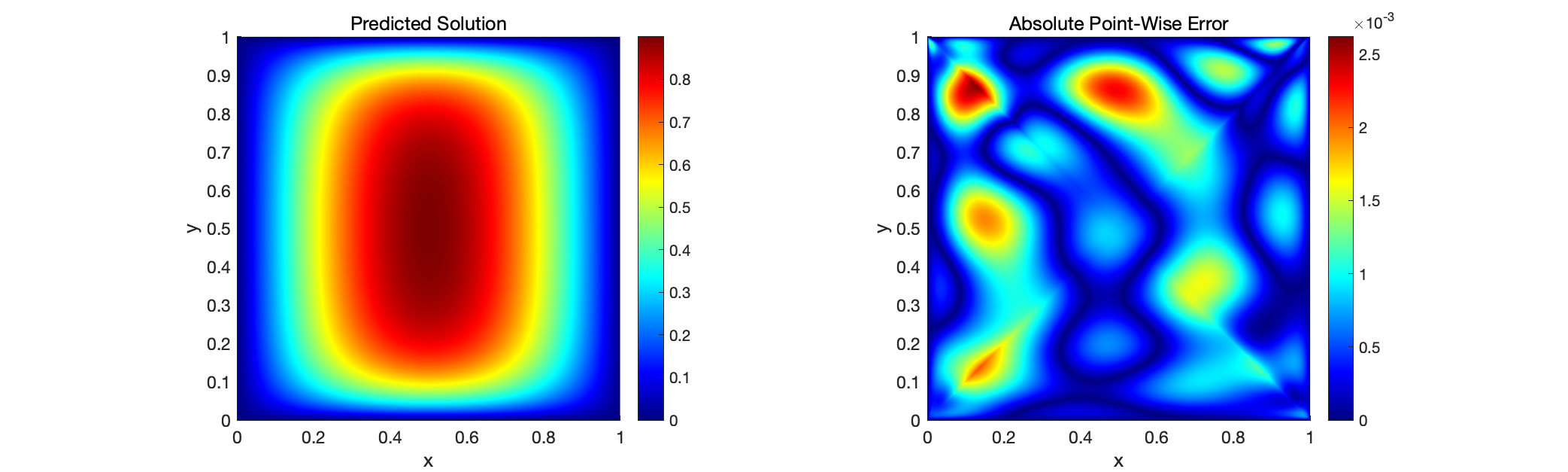}
        \caption{$\ep = 10^{-2}$}
    \end{subfigure}
    \begin{subfigure}{0.95\textwidth}
        \centering
        \includegraphics[width=\linewidth]{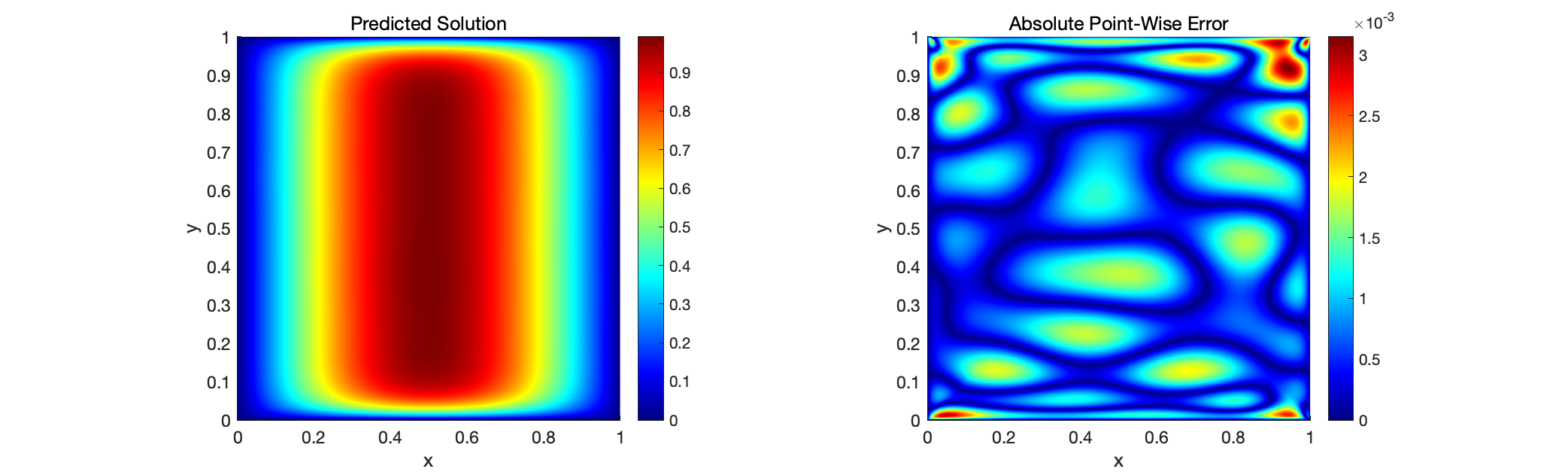}
        \caption{$\ep = 10^{-3}$}
    \end{subfigure}
        \begin{subfigure}{0.95\textwidth}
        \centering
        \includegraphics[width=\linewidth]{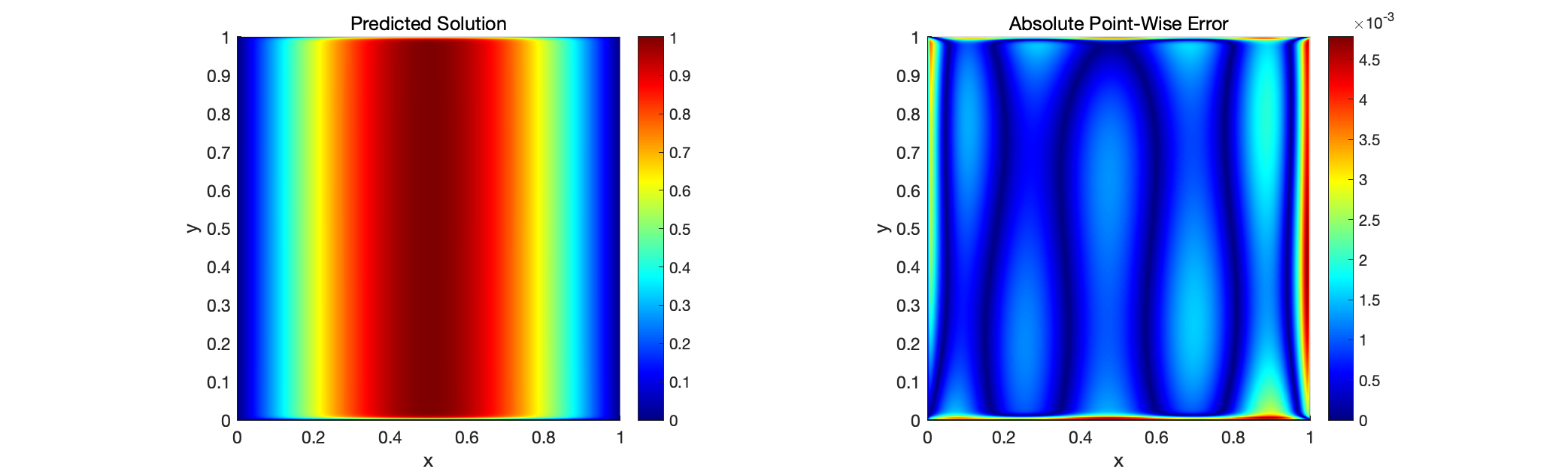}
        \caption{$\ep = 10^{-5}$}
    \end{subfigure}
    \caption{The x-y views for Figure \ref{expr2_surface_plots}.}
    \label{expr2_xy_plots}
\end{figure}

\begin{figure}
    \centering
    \begin{subfigure}{0.9\textwidth}
        \centering
        \includegraphics[width=\linewidth]{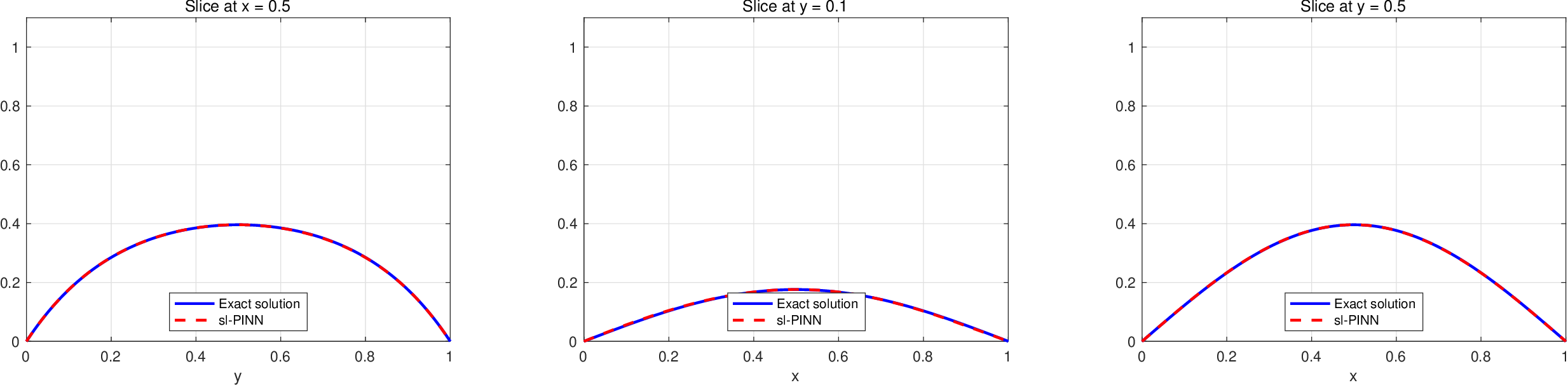}
        \caption{$\ep = 10^{-1}$}
    \end{subfigure}
    \vspace{1em}
    
        \begin{subfigure}{0.9\textwidth}
        \centering
        \includegraphics[width=\linewidth]{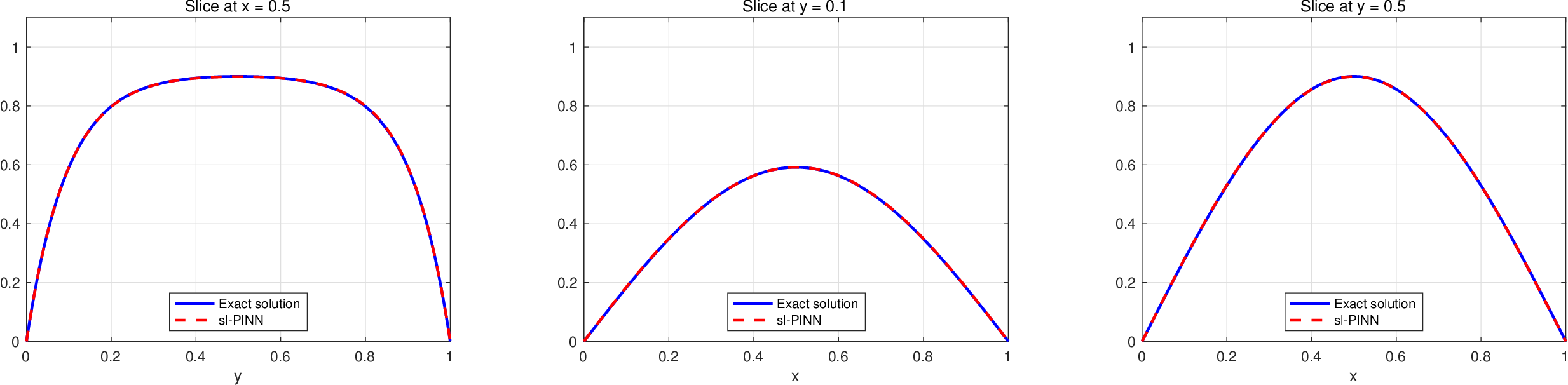}
        \caption{$\ep = 10^{-2}$}
    \end{subfigure}
    \vspace{1em}
    
    \begin{subfigure}{0.9\textwidth}
        \centering
        \includegraphics[width=\linewidth]{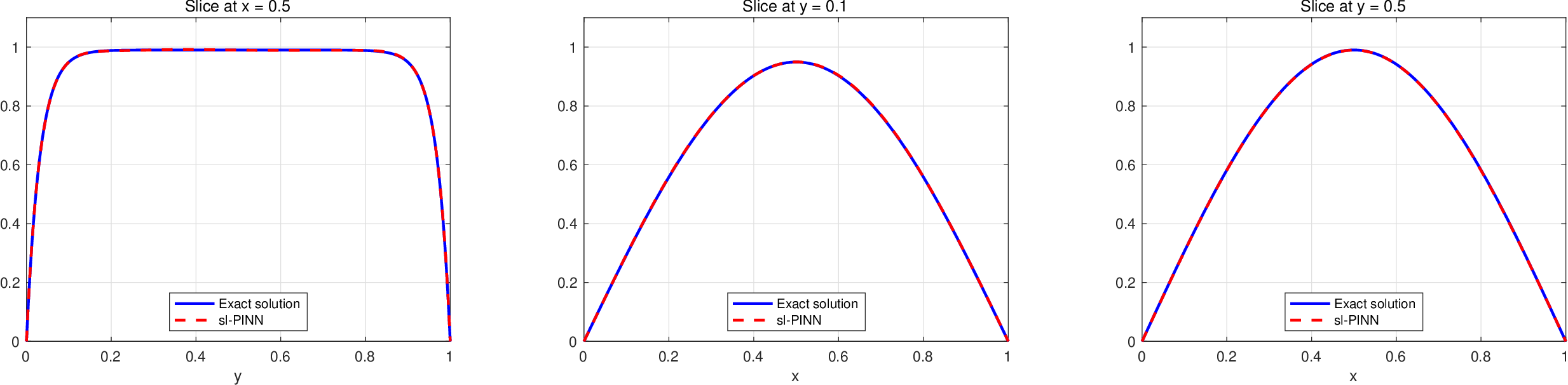}
        \caption{$\ep = 10^{-3}$}
    \end{subfigure}
    \vspace{1em}
    
    \begin{subfigure}{0.9\textwidth}
        \centering
        \includegraphics[width=\linewidth]{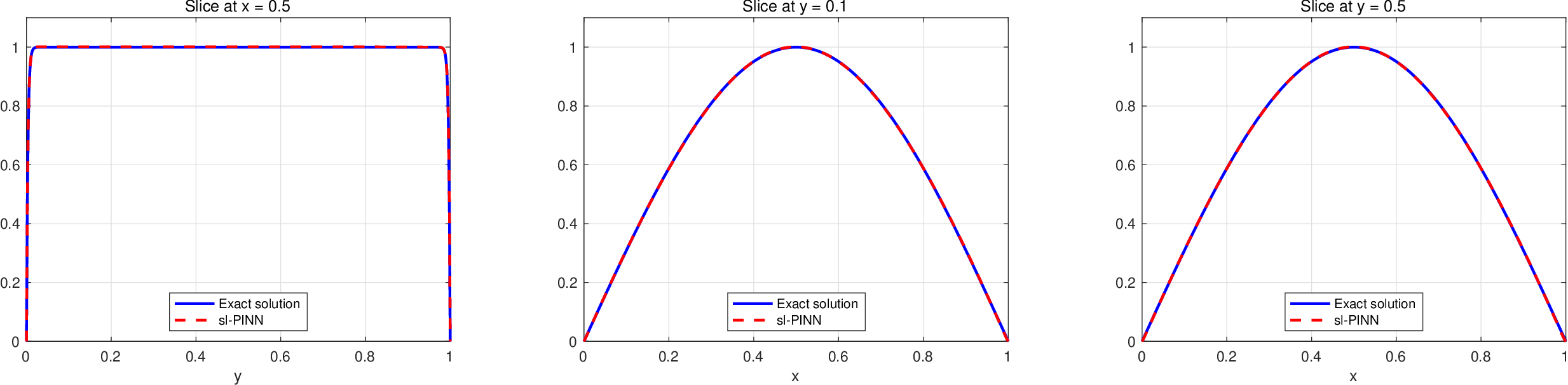}
        \caption{$\ep = 10^{-5}$}
    \end{subfigure}
        \caption{The slice views for Figure \ref{expr2_surface_plots}.}
    \label{expr2_slice_plots}
\end{figure}

Figures~\ref{expr1_surface_plots} – \ref{expr2_slice_plots} display the predicted solutions and pointwise absolute errors for the case when $f = \sin(\pi x)$; Figures ~\ref{expr1_surface_plots} – \ref{expr1_slice_plots} for PINNs and Figures~\ref{expr2_surface_plots} – \ref{expr2_slice_plots} for sl-PINNs. Notably, when $\ep$ is small, i.e., \( \epsilon = 10^{-3} , \, 10^{-5} \), 
our sl-PINN produce accurate predicted solutions while 
the PINN predictions \( u_\Theta \) show overshooting or oscillations near the boundary, indicating instability in steep-layer regimes. 
In fact, %
the sl-PINN, which incorporates boundary layer correctors, is better suited for problems with steep boundary layers with \( \epsilon = 10^{-3} \) and \( 10^{-5} \), and it delivers significantly improved accuracy.

\begin{figure}
    \centering
    \begin{subfigure}{0.95\textwidth}
        \centering
        \includegraphics[width=\linewidth]{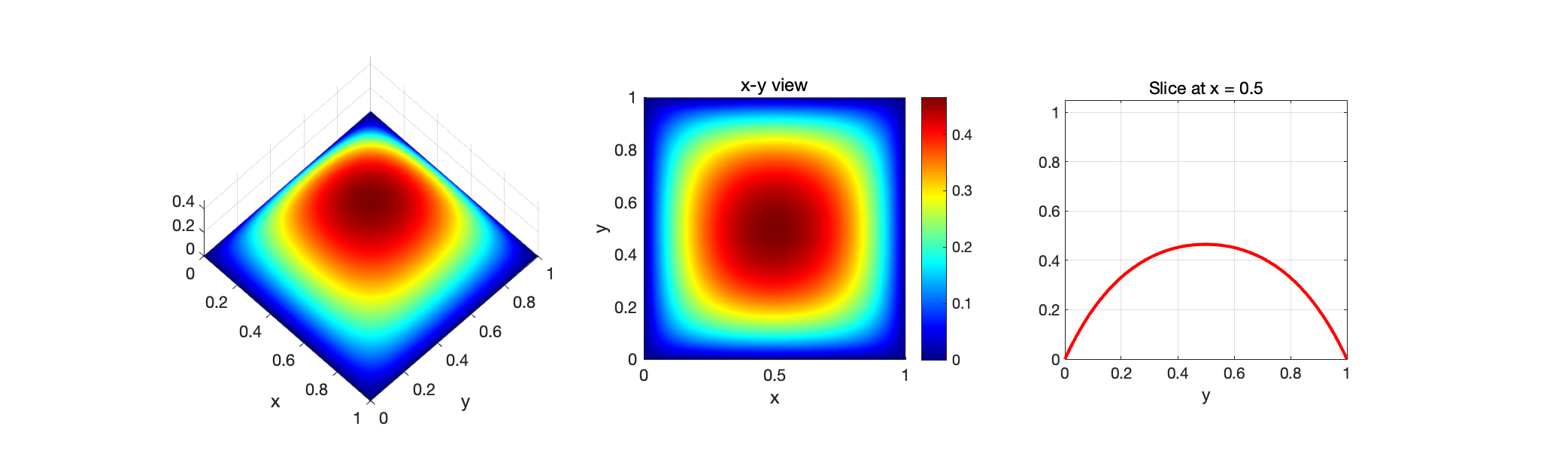}
    \end{subfigure}
    \vspace{1em}
    
        \begin{subfigure}{0.95\textwidth}
        \centering
        \includegraphics[width=\linewidth]{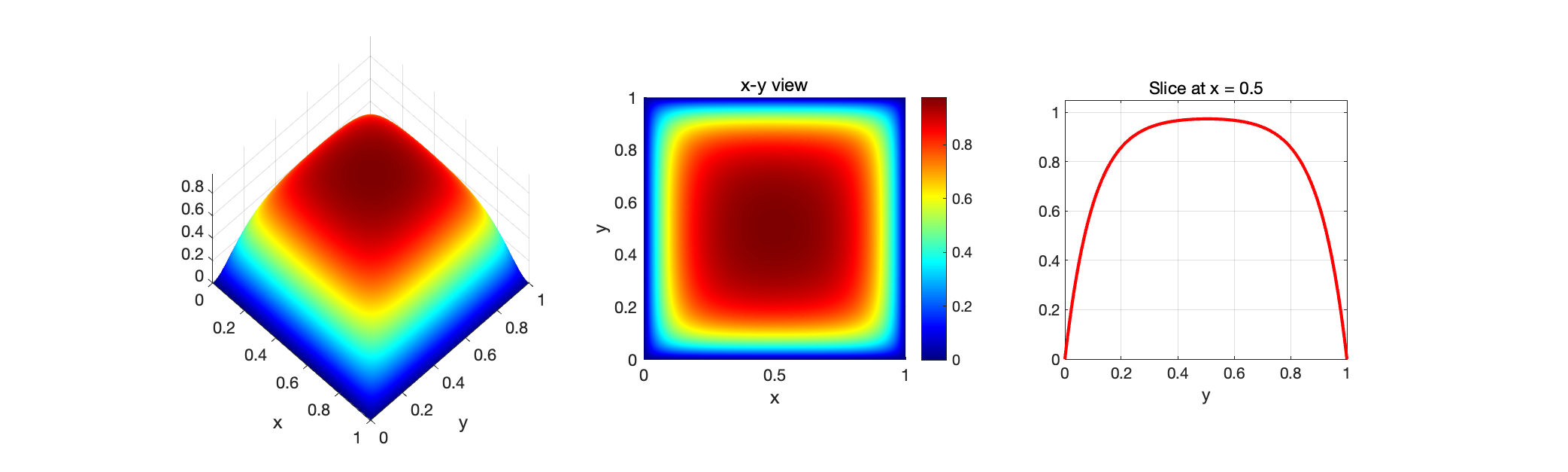}
    \end{subfigure}
    \vspace{1em}
    
    \begin{subfigure}{0.95\textwidth}
        \centering
        \includegraphics[width=\linewidth]{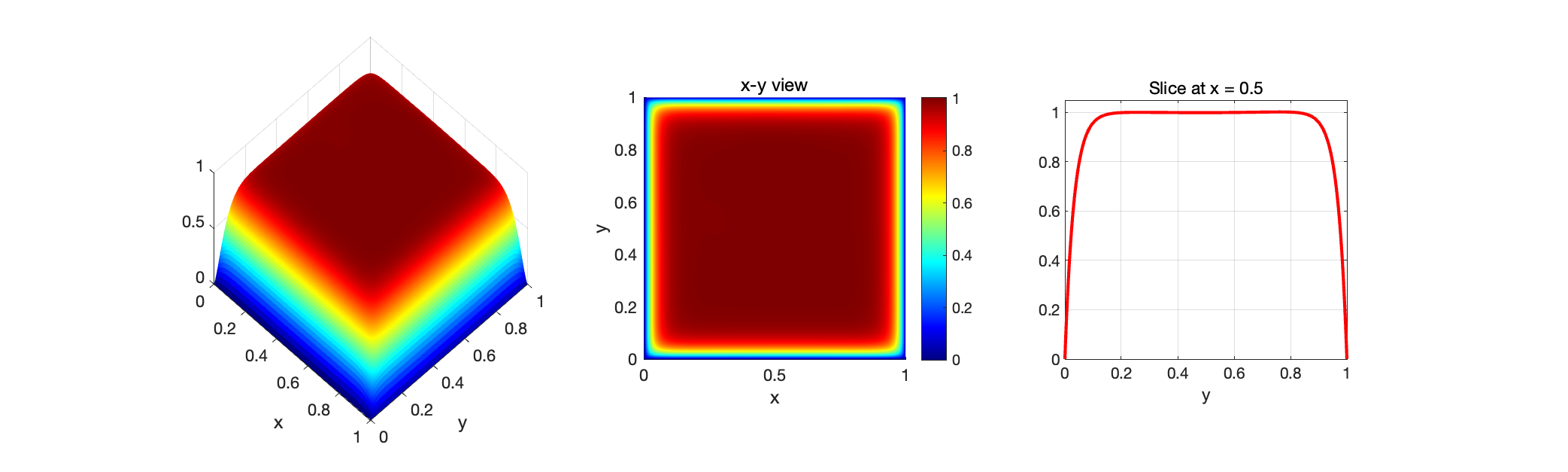}
    \end{subfigure}
    \vspace{1em}
    
    \begin{subfigure}{0.95\textwidth}
        \centering
        \includegraphics[width=\linewidth]{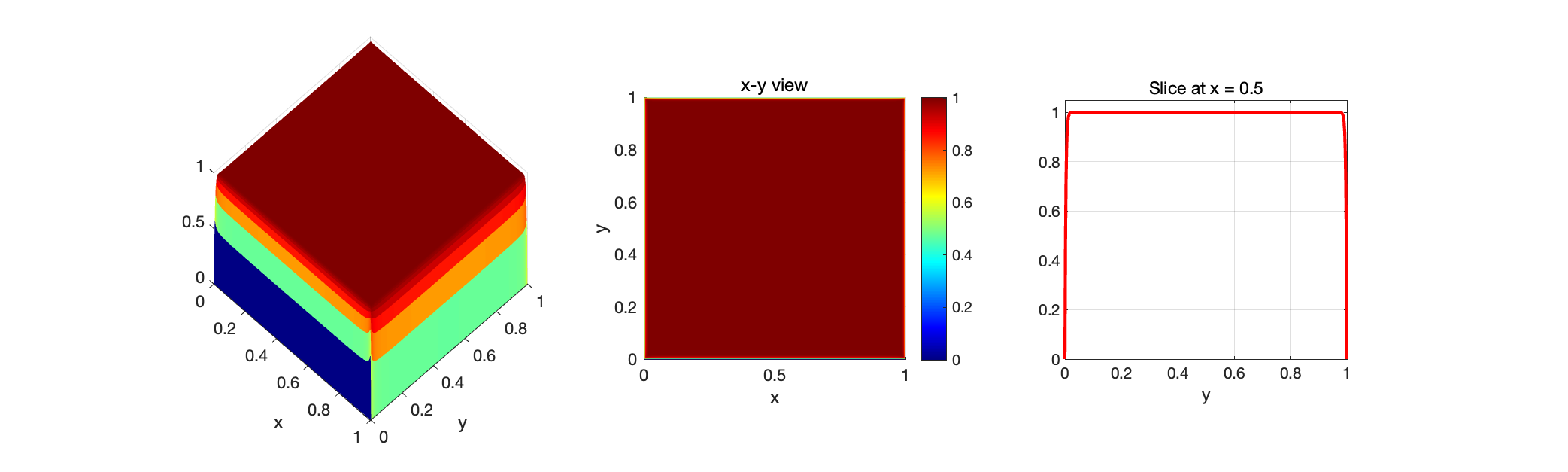}
    \end{subfigure}
        \caption{sl-PINN predictions $\widetilde{u}_\Theta$ for the solution $u$ to (\ref{rd_2d}) with $f = 1$ in a {\bf square domain} with $M = 2,304$. First row: $\ep = 10^{-1}$; Second row: $\ep = 10^{-2}$; Third row: $\ep = 10^{-3}$; Fourth row: $\ep = 10^{-5}$.}
    \label{fig_square}
\end{figure}

\begin{figure}
    \begin{subfigure}{0.7\textwidth}
        \centering
        \includegraphics[width=\linewidth]{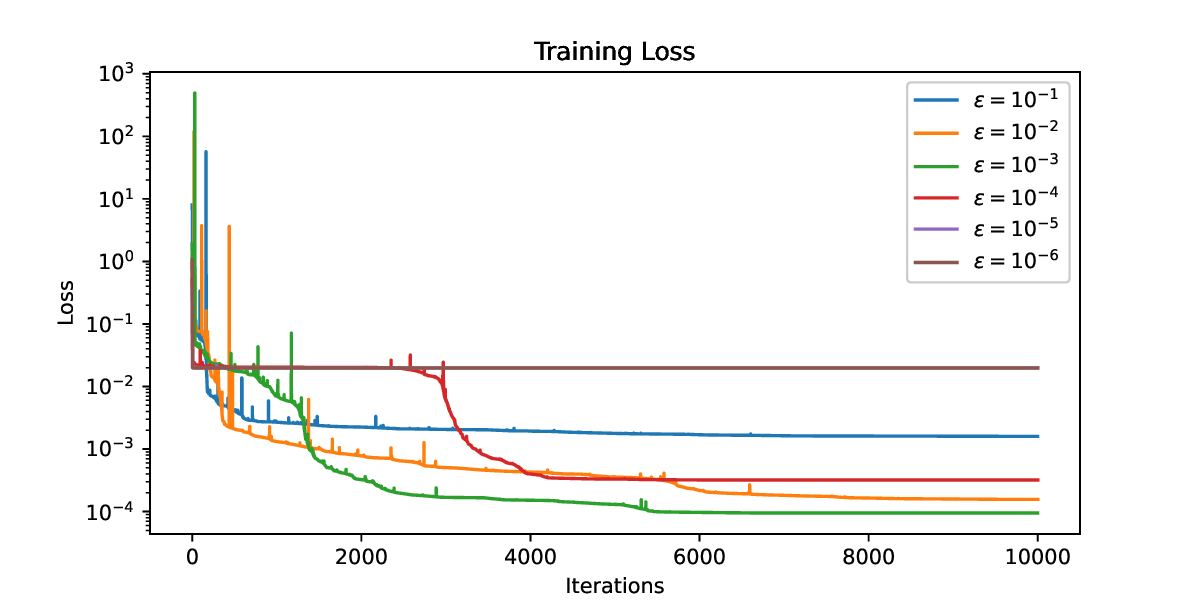}
        \caption{sl-PINNs for a triangle domain ($N=3$), Figure\ \ref{fig_tri}}
    \end{subfigure}\\
    \begin{subfigure}{0.7\textwidth}
        \centering
        \includegraphics[width=\linewidth]{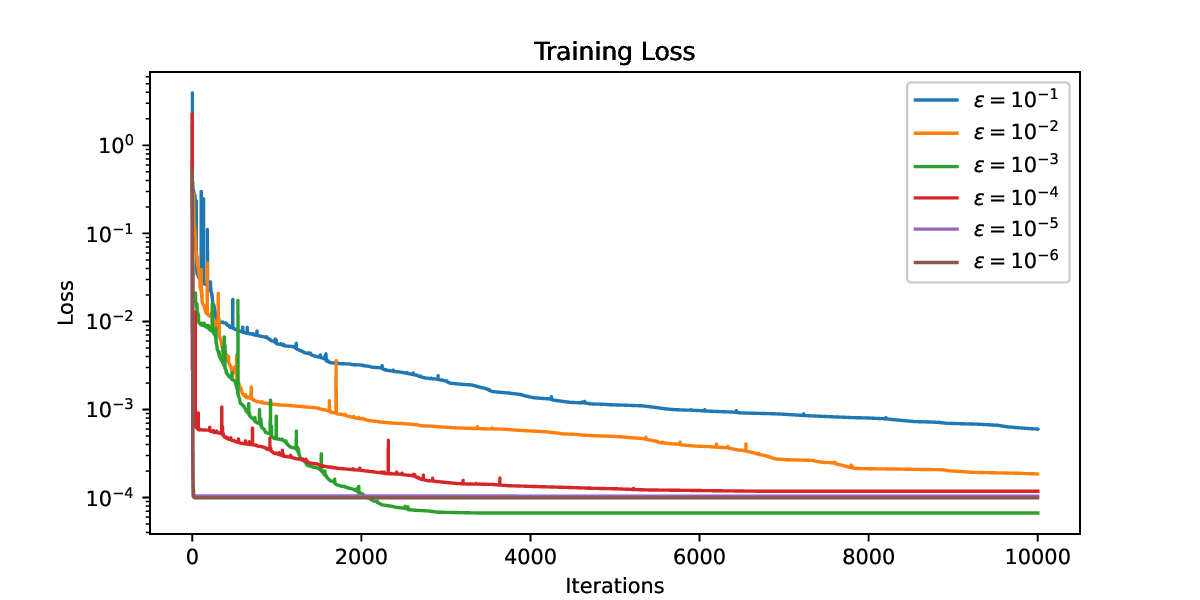}
        \caption{sl-PINNs a quadrangle domain ($N=4$), Figure\ \ref{fig_quad}}
    \end{subfigure}\\
    \begin{subfigure}{0.7\textwidth}
        \centering
        \includegraphics[width=\linewidth]{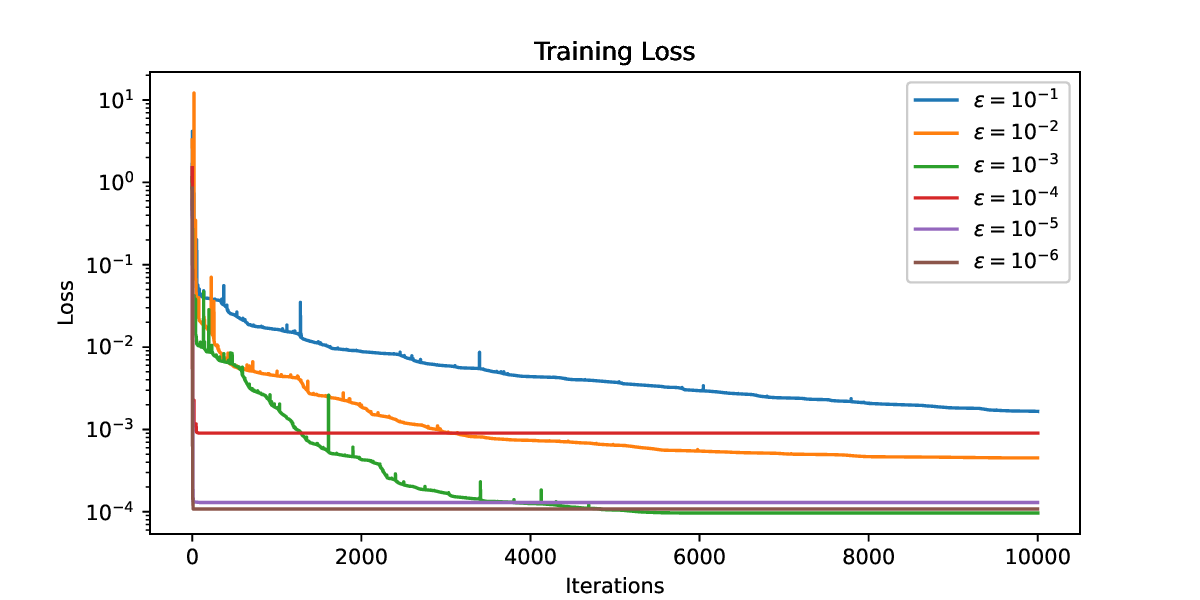}
        \caption{sl-PINNs for a pentagon domain ($N=5$), Figure\ \ref{fig_pent}}
    \end{subfigure}%
        \caption{The loss values $\mathcal{L}_p(\Theta)$ for   (\ref{rd_2d}) with $f=1$ during the training process for $\widetilde{u}_\Theta$ on convex polygonal domains with $N$ vertices.}
    \label{plotloss22}
\end{figure}

\begin{figure}
    \centering
    \begin{subfigure}{0.95\textwidth}
        \centering
        \includegraphics[width=\linewidth]{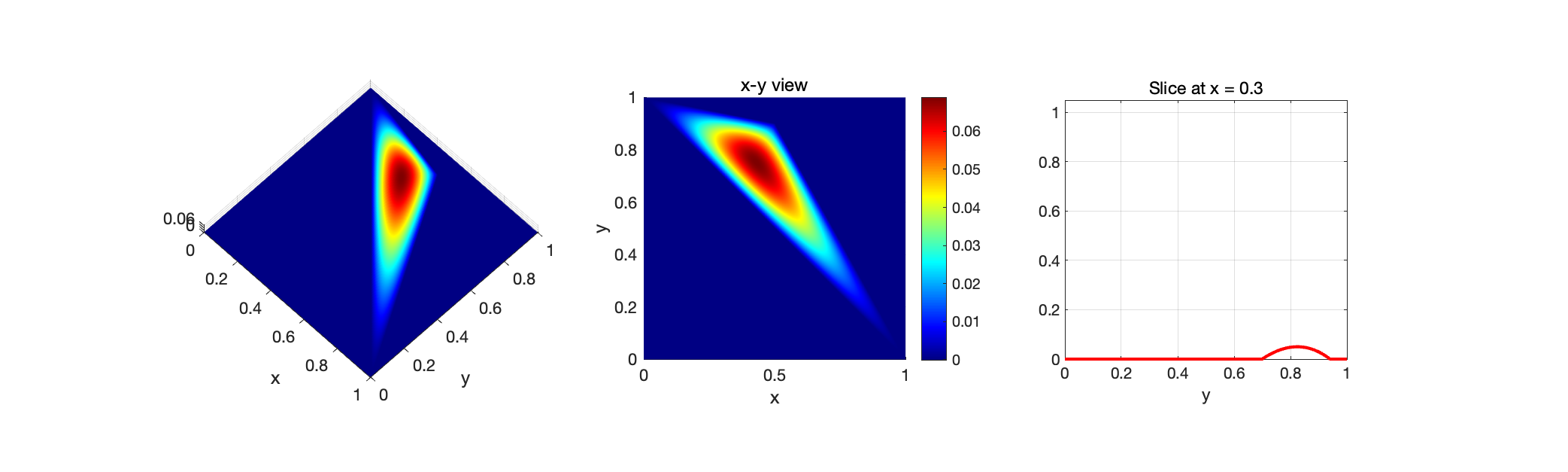}
    \end{subfigure}
    \vspace{1em}
    
        \begin{subfigure}{0.95\textwidth}
        \centering
        \includegraphics[width=\linewidth]{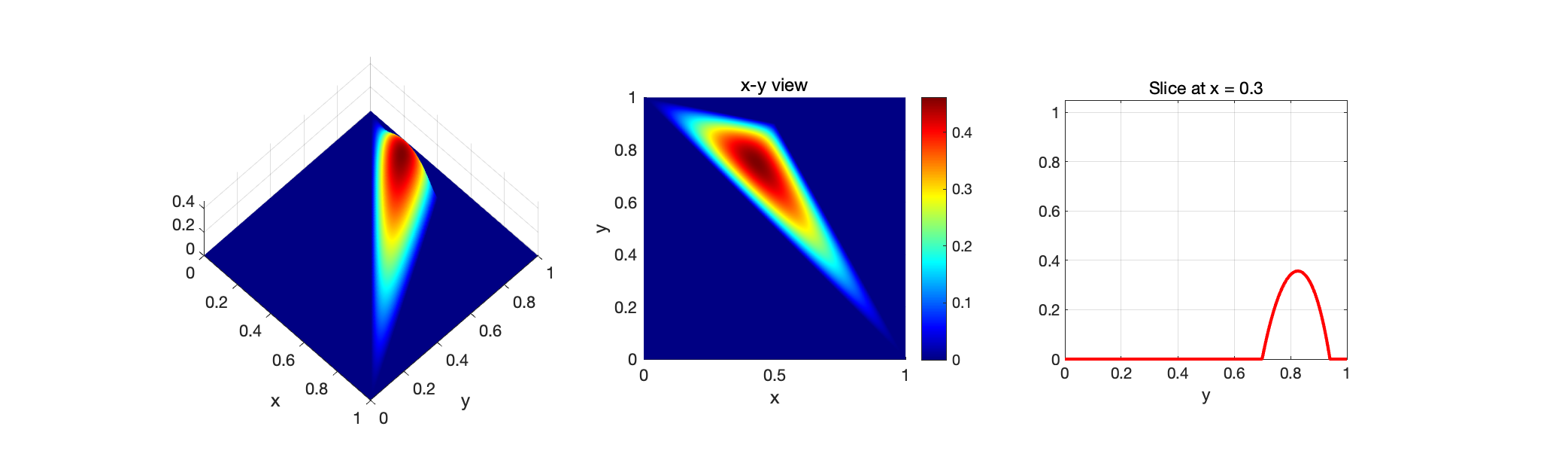}
    \end{subfigure}
    \vspace{1em}
    
    \begin{subfigure}{0.95\textwidth}
        \centering
        \includegraphics[width=\linewidth]{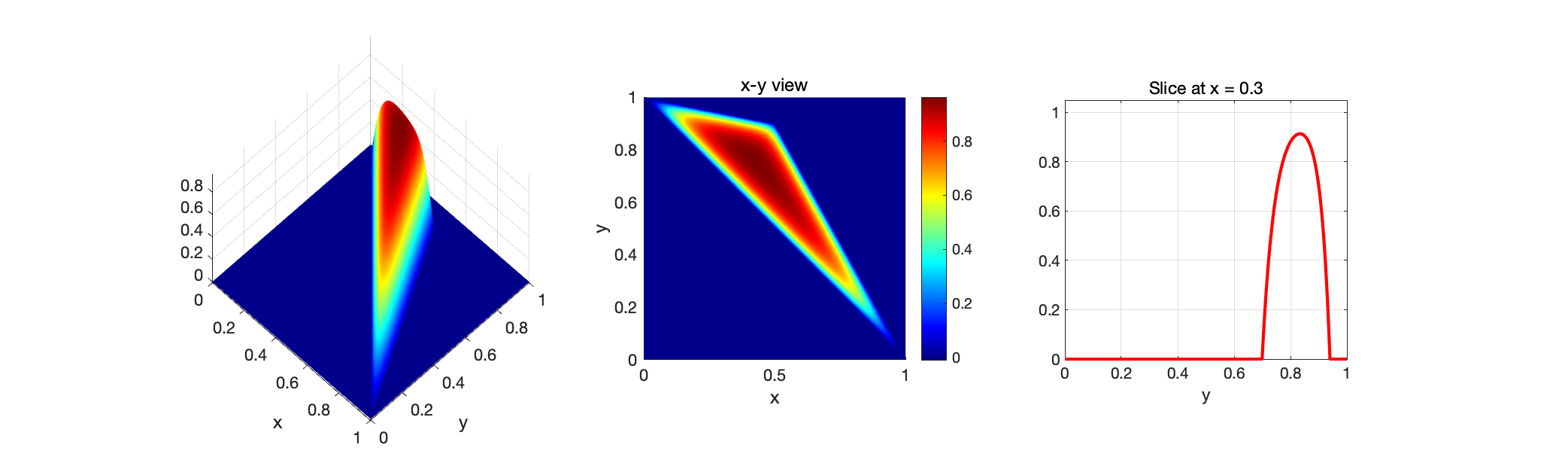}
    \end{subfigure}
    \vspace{1em}
    
    \begin{subfigure}{0.95\textwidth}
        \centering
        \includegraphics[width=\linewidth]{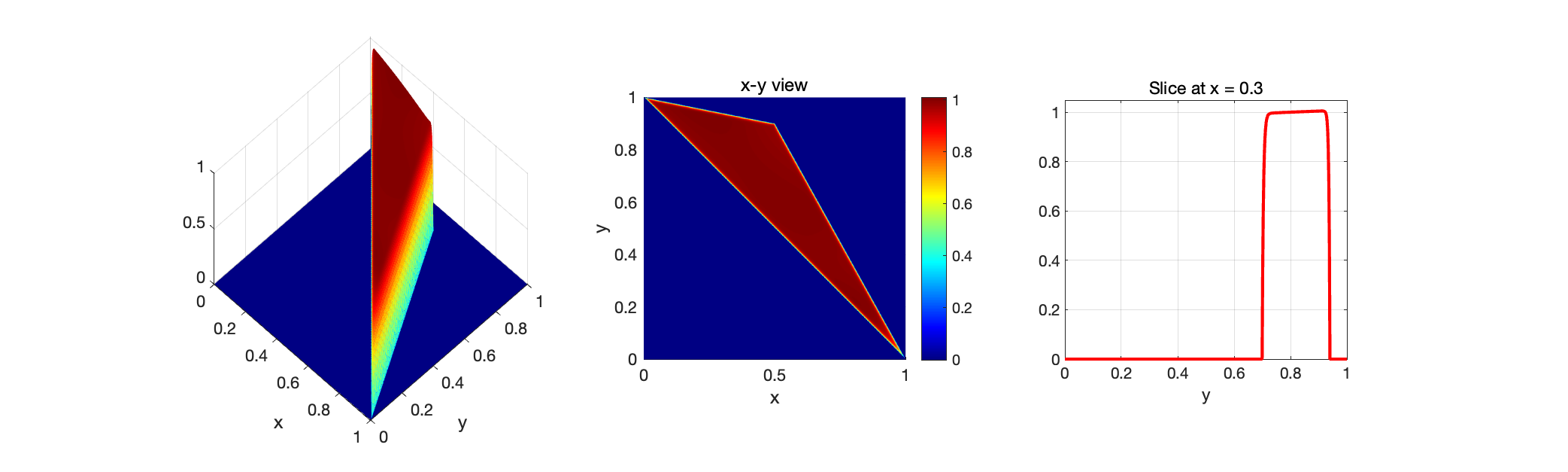}
    \end{subfigure}
        \caption{sl-PINN predictions $\widetilde{u}_\Theta$ for the solution $u$ to (\ref{rd_2d}) with $f = 1$ in a triangle domain ($N=3$) with $M = 463$. First row: $\ep = 10^{-1}$; Second row: $\ep = 10^{-2}$; Third row: $\ep = 10^{-3}$; Fourth row: $\ep = 10^{-5}$.}
    \label{fig_tri}
\end{figure}

\begin{figure}
    \centering
    \begin{subfigure}{0.95\textwidth}
        \centering
        \includegraphics[width=\linewidth]{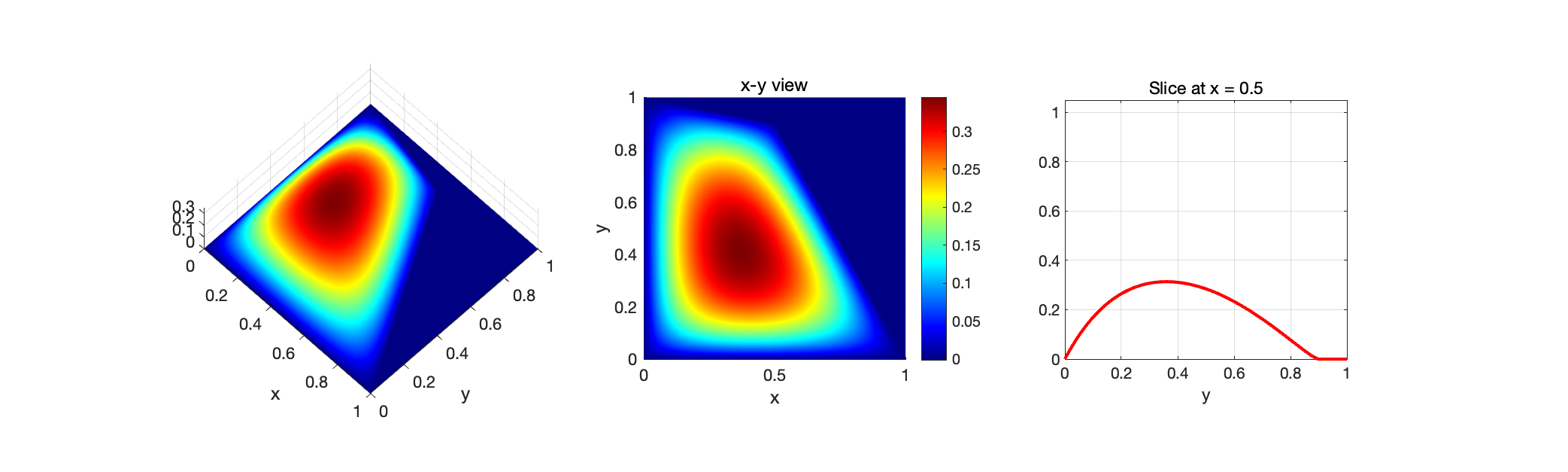}
    \end{subfigure}
    \vspace{1em}
    
        \begin{subfigure}{0.95\textwidth}
        \centering
        \includegraphics[width=\linewidth]{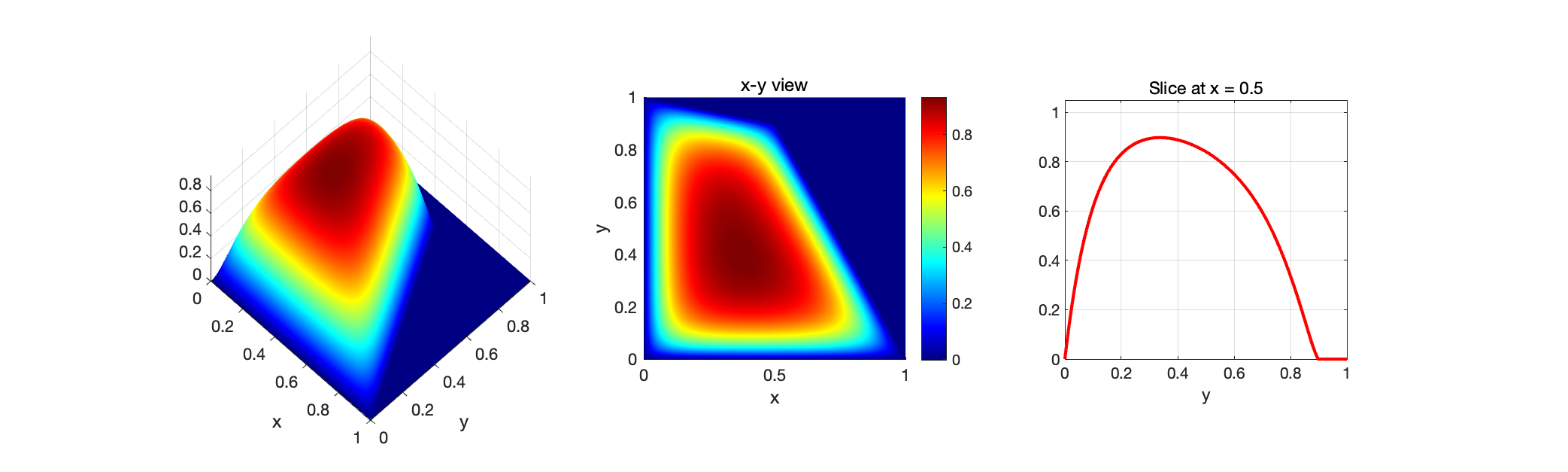}
    \end{subfigure}
    \vspace{1em}
    
    \begin{subfigure}{0.95\textwidth}
        \centering
        \includegraphics[width=\linewidth]{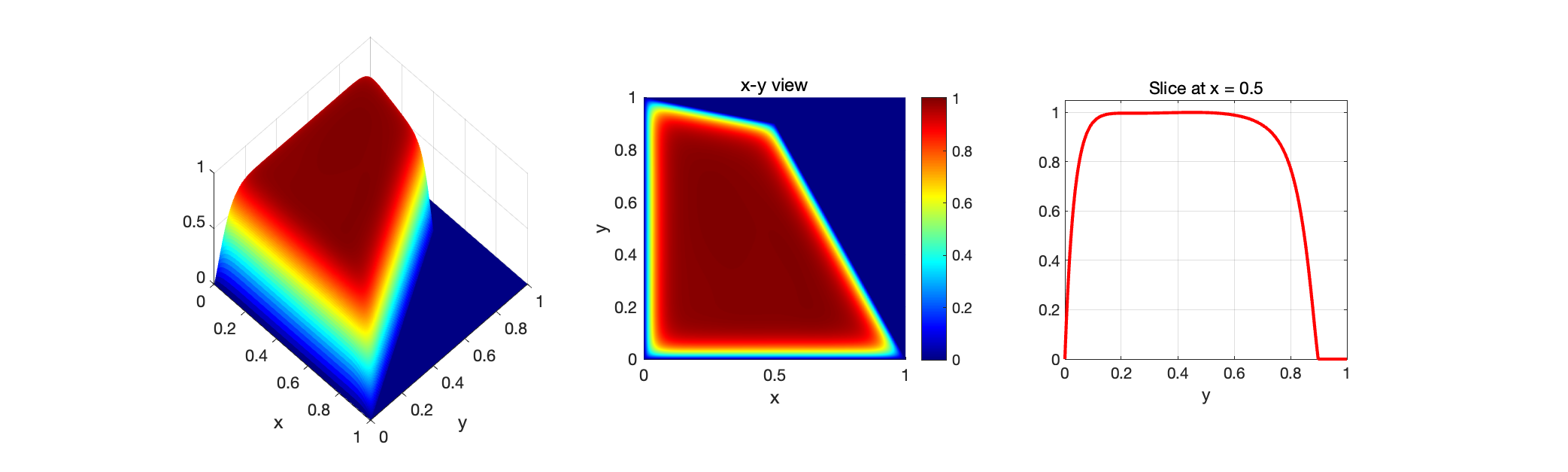}
    \end{subfigure}
    \vspace{1em}
    
    \begin{subfigure}{0.95\textwidth}
        \centering
        \includegraphics[width=\linewidth]{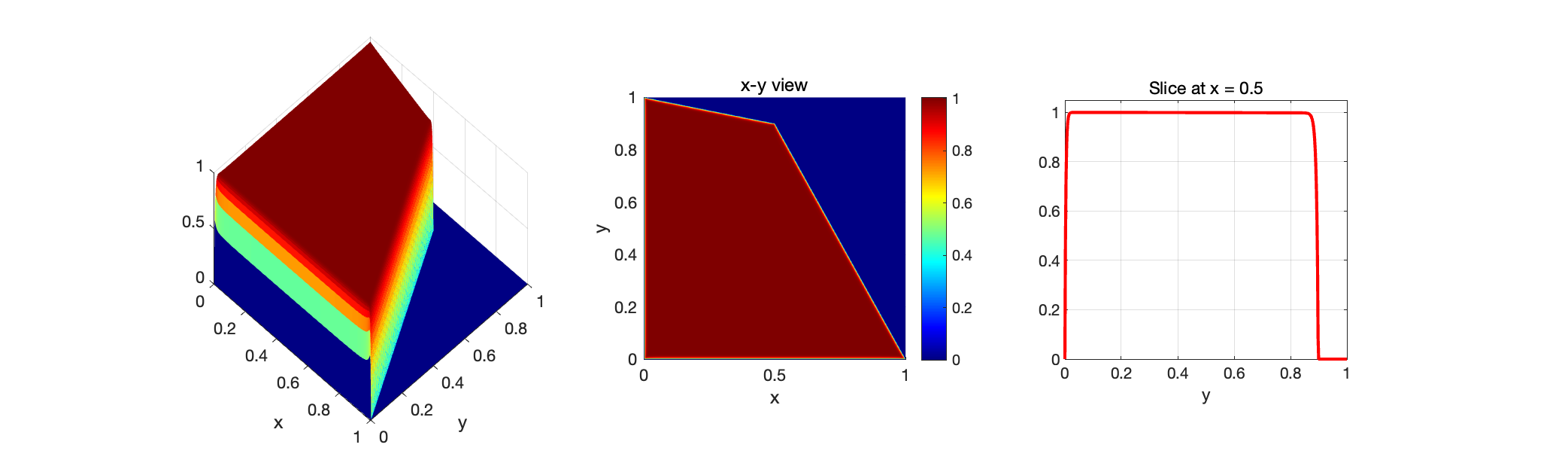}
    \end{subfigure}
        \caption{$sl$-PINN predictions $\widetilde{u}_\Theta$ for the solution $u$ to (\ref{rd_2d}) with $f = 1$ in a quadrangle domain ($N=4$) with $M = 1629$. First row: $\ep = 10^{-1}$; Second row: $\ep = 10^{-2}$; Third row: $\ep = 10^{-3}$; Fourth row: $\ep = 10^{-5}$.}
    \label{fig_quad}
\end{figure}

\begin{figure}
    \centering
    \begin{subfigure}{0.95\textwidth}
        \centering
        \includegraphics[width=\linewidth]{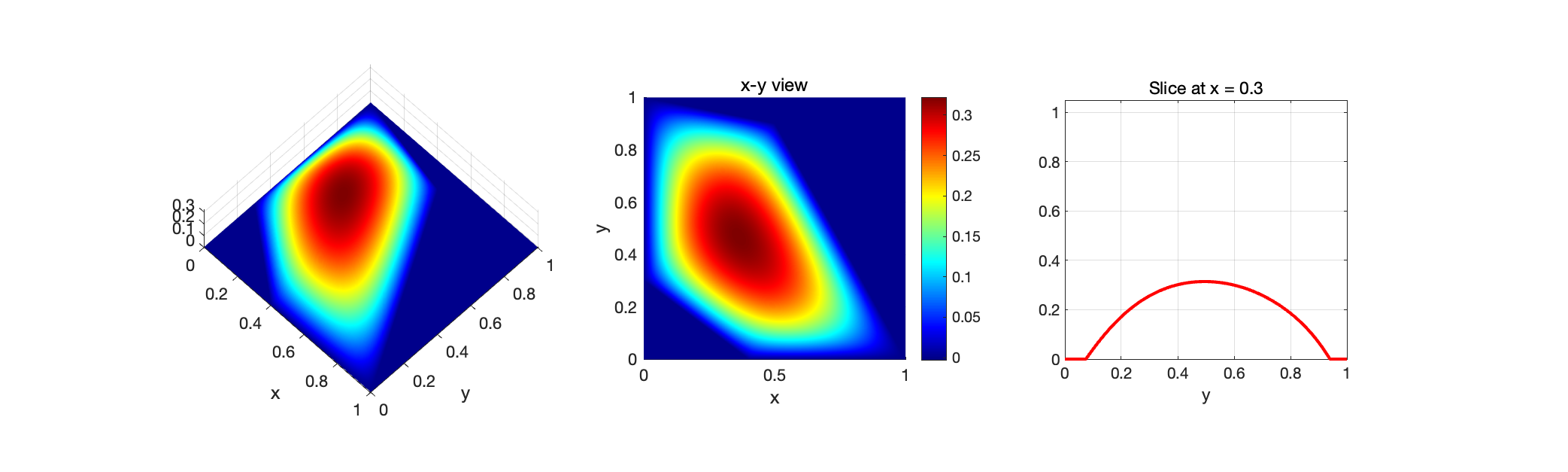}
    \end{subfigure}
    \vspace{1em}
    
        \begin{subfigure}{0.95\textwidth}
        \centering
        \includegraphics[width=\linewidth]{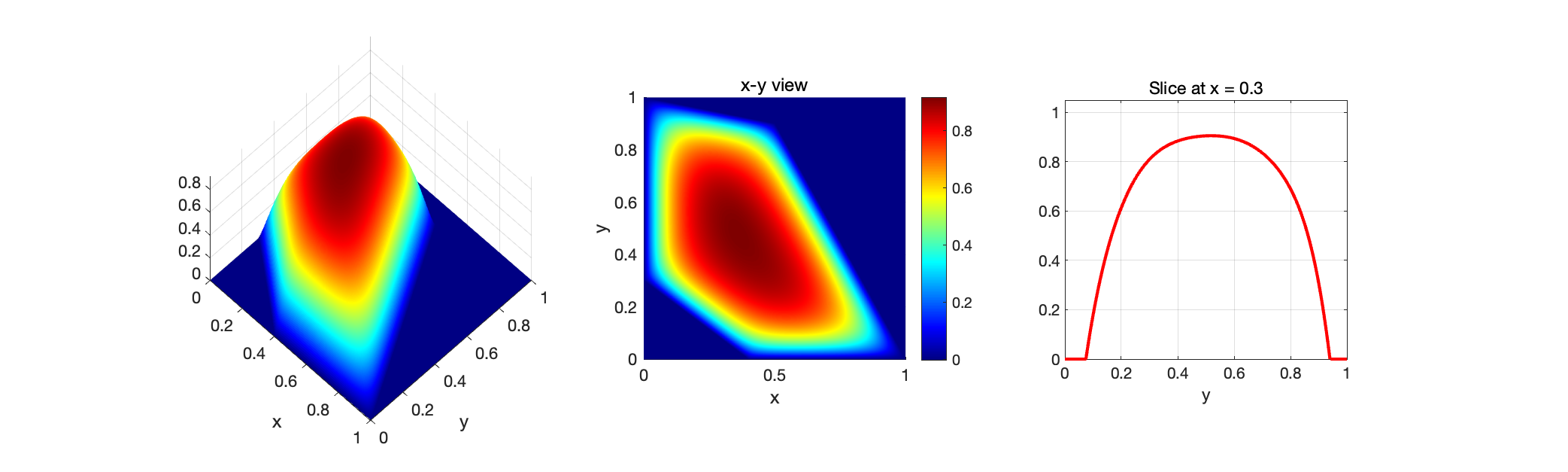}
    \end{subfigure}
    \vspace{1em}
    
    \begin{subfigure}{0.95\textwidth}
        \centering
        \includegraphics[width=\linewidth]{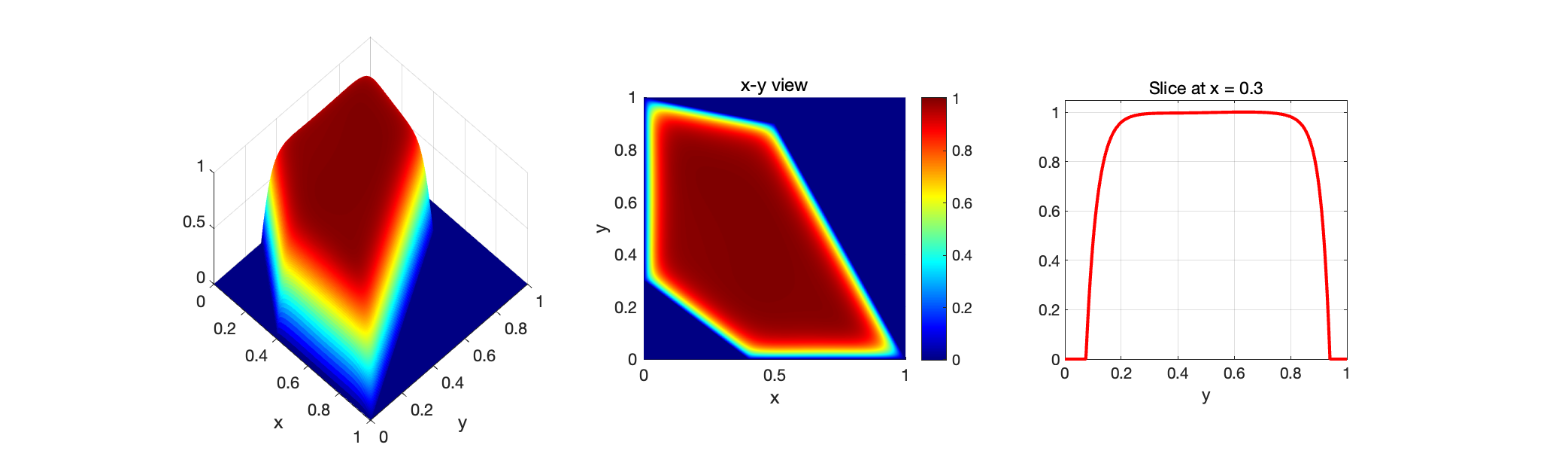}
    \end{subfigure}
    \vspace{1em}
    
    \begin{subfigure}{0.95\textwidth}
        \centering
        \includegraphics[width=\linewidth]{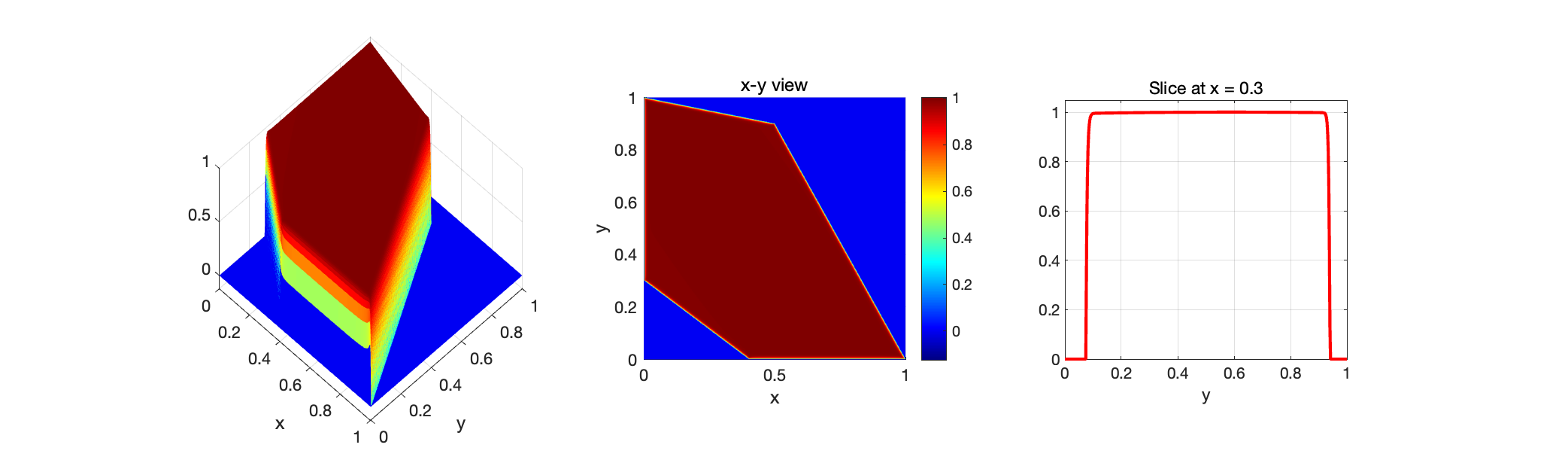}
    \end{subfigure}
        \caption{sl-PINN predictions $\widetilde{u}_\Theta$ for the solution $u$ to (\ref{rd_2d}) with $f = 1$ in a pentagon domain ($N=5$) with $M = 1503$. First row: $\ep = 10^{-1}$; Second row: $\ep = 10^{-2}$; Third row: $\ep = 10^{-3}$; Fourth row: $\ep = 10^{-5}$.}
    \label{fig_pent}
\end{figure}

\begin{figure}
    \centering
    \begin{subfigure}{0.95\textwidth}
        \centering
        \includegraphics[width=\linewidth]{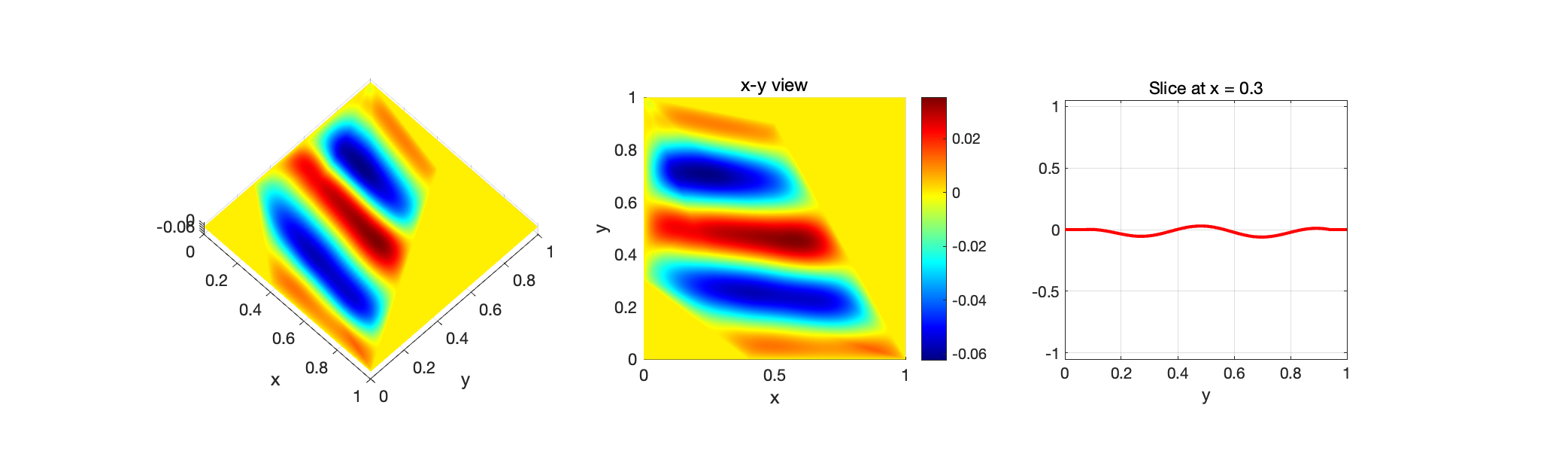}
    \end{subfigure}
    \vspace{1em}
    
        \begin{subfigure}{0.95\textwidth}
        \centering
        \includegraphics[width=\linewidth]{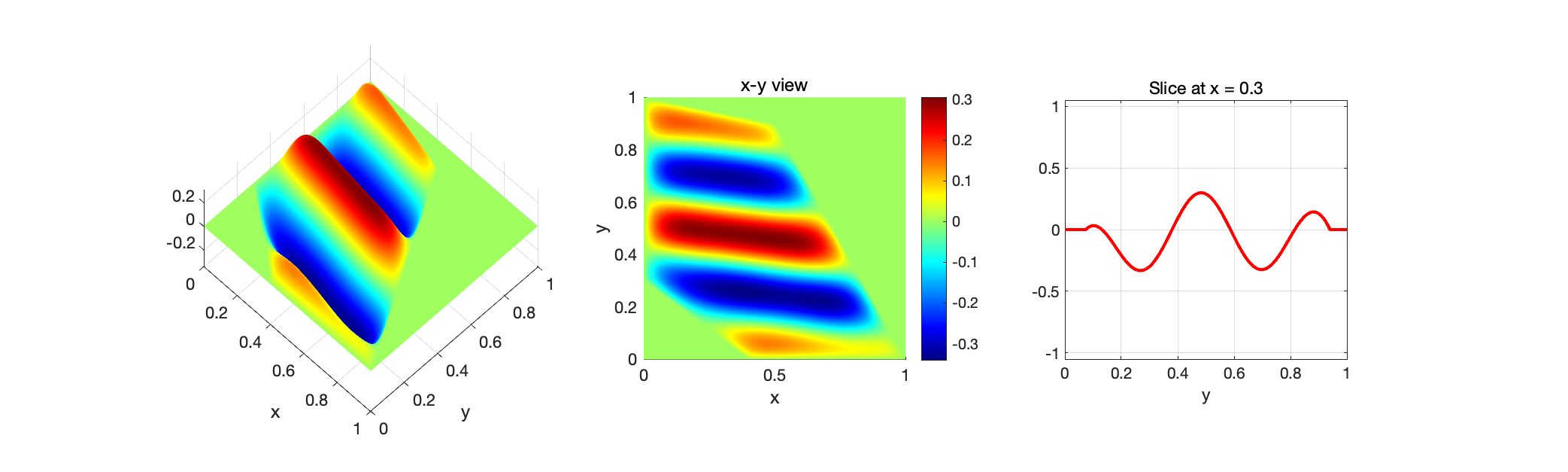}
    \end{subfigure}
    \vspace{1em}
    
    \begin{subfigure}{0.95\textwidth}
        \centering
        \includegraphics[width=\linewidth]{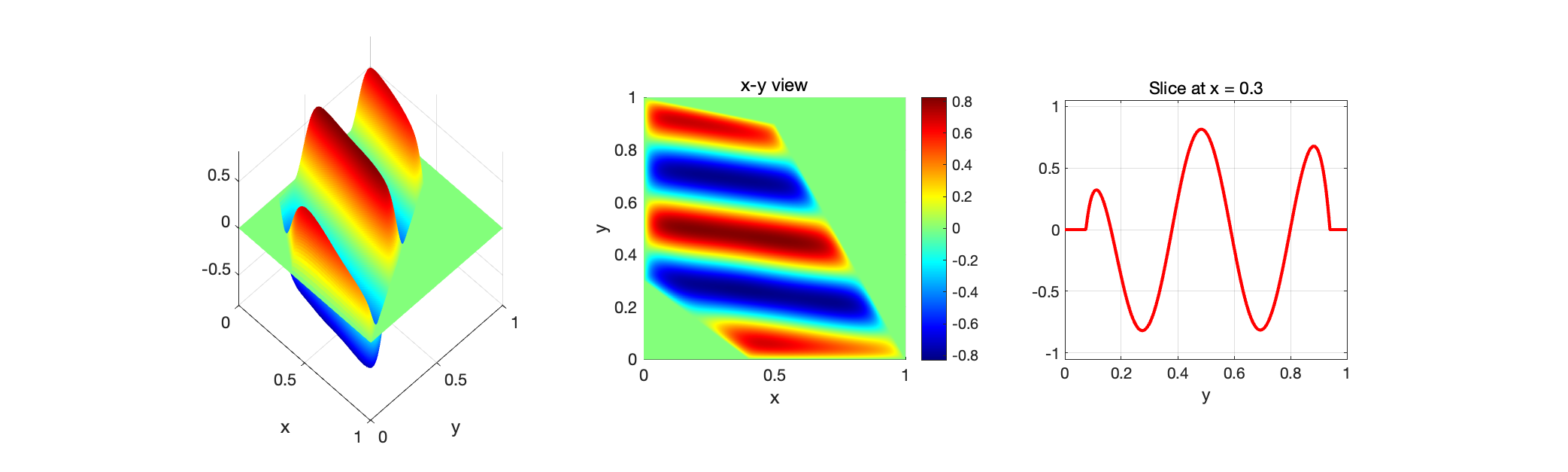}
    \end{subfigure}
    \vspace{1em}
    
    \begin{subfigure}{0.95\textwidth}
        \centering
        \includegraphics[width=\linewidth]{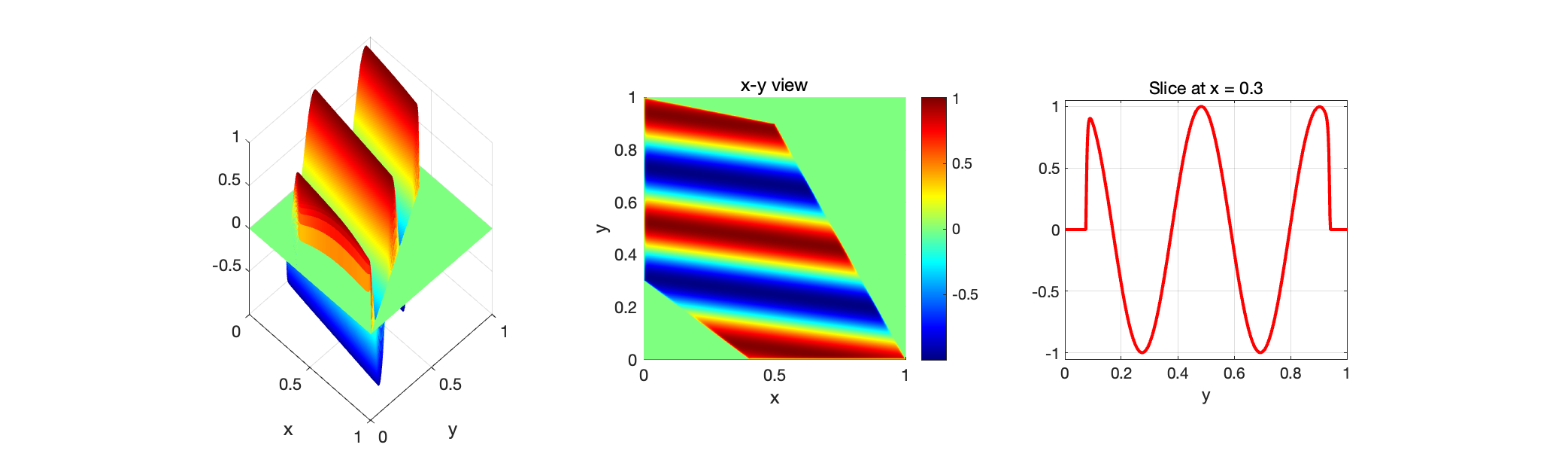}
    \end{subfigure}
        \caption{sl-PINN predictions $\widetilde{u}_\Theta$ for the solution $u$ to (\ref{rd_2d}) with $f = \sin(2x+15y)$ in a pentagon domain ($N=5$) with $M = 1503$. First row: $\ep = 10^{-1}$; Second row: $\ep = 10^{-2}$; Third row: $\ep = 10^{-3}$; Fourth row: $\ep = 10^{-5}$.}
    \label{fig_pent_2}
\end{figure}

Simulations on more complex polygonal domains appear in   Figures~\ref{fig_square} – \ref{fig_pent}; triangular, quadrilateral, and pentagonal domains, and the corresponding loss comparisonis provided in Figure~\ref{plotloss22}.
More general external force, \( f = \sin(2x + 15y) \),  is considered  in Figure~\ref{fig_pent_2} as well.  
All these simulations confirm that our new sl-PINN method 
captures well the steep behavior of solutions near the boundary and corners, and hence it 
outperforms the conventional PINN method for the singular perturbation problem (\ref{rd_2d}). 
In fact, %
we numerically verify that sl-PINN is clearly more effective for small value of \( \epsilon \), where standard PINN struggles with oscillations and reduced accuracy.

\section{Conclusion}\label{S.con}
In this work, we developed a novel singular-layer Physics-Informed Neural Network (sl-PINN) framework tailored for the steep reaction-diffusion equations in convex polygonal domains. By explicitly incorporating analytically derived corner boundary layer correctors into the neural network architecture, our sl-PINN approach successfully captures the multiscale behavior of solutions, especially in the presence of sharp gradients and corner singularities that arise in the small-diffusivity regime.
Numerical experiments across various polygonal domains demonstrated that our sl-PINNs significantly outperform standard PINNs in both accuracy and stability when the diffusive parameter $\ep$ is small. These improvements are most notable in regimes where traditional PINNs suffer from oscillations or overshooting near boundaries and corners. 
This study highlights the potential of combining analytical insight with deep learning to investigate singular perturbation problems. In future work, we aim to extend this methodology to nonlinear reaction-diffusion systems, non-convex geometries, and three-dimensional domains.

\section*{Acknowledgments}
\noindent 
The work of Y. Hong was supported by Basic Science Research Program through the National Research Foundation of Korea (NRF) funded by the Korea government(MSIT) (RS-2023-00219980), and by Institute of Information \& communications Technology Planning \& Evaluation (IITP) grant funded by the Korea government(MSIT) [NO.RS-2021-II211343, Artificial Intelligence Graduate School Program (Seoul National University)].
Jung was supported by
the National Research Foundation of Korea (NRF) grant funded by the Korea government (MSIT) (No. 2023R1A2C1003120).

\clearpage

\begin{table}[]
\begin{tabular}{|l|ll|ll|}
\hline
                   & {\textbf{PINNs}}                                 &                             & {\textbf{sl-PINNs}}                                      &                             \\ \hline
                   & \multicolumn{1}{l|}{Relative $L^{2}$ error} & Relative $L^{\infty}$ error & \multicolumn{1}{l|}{Relative $L^{2}$ error} & Relative $L^{\infty}$ error \\ \hline
$\epsilon=10^{-1}$ & \multicolumn{1}{l|}{\textbf{3.6967e-05}}             & \textbf{5.8782e-05}                  & \multicolumn{1}{l|}{3.4729e-03}             & 6.0572e-03                  \\
$\epsilon=10^{-2}$ & \multicolumn{1}{l|}{\textbf{1.6348e-04}}             & \textbf{3.2611e-04}                  & \multicolumn{1}{l|}{1.4865e-03}             & 2.9070e-03                  \\
$\epsilon=10^{-3}$ & \multicolumn{1}{l|}{3.9560e-03}             & 1.6116e-02                  & \multicolumn{1}{l|}{\textbf{1.3413e-03}}             & \textbf{3.1807e-03}                  \\
$\epsilon=10^{-4}$ & \multicolumn{1}{l|}{5.0829e-02}             & 4.9066e-01                  & \multicolumn{1}{l|}{\textbf{2.4664e-03}}             & \textbf{1.0469e-02}                  \\
$\epsilon=10^{-5}$ & \multicolumn{1}{l|}{1.7431e-01}             & 1.7249e+00                  & \multicolumn{1}{l|}{\textbf{1.6187e-03}}             & \textbf{4.7780e-03}                  \\
$\epsilon=10^{-6}$ & \multicolumn{1}{l|}{7.5283e-02}             & 6.8502e-01                  & \multicolumn{1}{l|}{\textbf{8.0237e-04}}             & \textbf{3.3743e-03}                  \\ \hline
\end{tabular}
\caption{Comparison between PINNs (\ref{pinn_1}), $u_\Theta$, sl-PINNs (\ref{u_tilde_poly1}), $\widetilde{u}_\Theta$, and the exact solutions (\ref{sol_2d_rec}), $u_{EX}$, for (\ref{rd_2d}) with  $f=\sin(\pi x)$.}
\label{table1}
\end{table}

\end{document}